\documentclass[12pt,reqno]{amsart}

\usepackage{amssymb,mathtools,mathrsfs}
\usepackage{enumitem}
\usepackage{array}
\usepackage{microtype}
\usepackage[all,cmtip]{xy}
\usepackage{cite}
\usepackage{tikz}
\usetikzlibrary{arrows}
\usepackage[colorlinks=true,linkcolor=blue,citecolor=green,urlcolor=black]{hyperref}

\newtheorem{theorem}{Theorem}[section]
\newtheorem*{conjecture}{Conjecture}
\newtheorem*{densityproblem}{Density Problem}
\newtheorem{theoremenglish}[theorem]{Theorem}

\newtheorem{corollaryenglish}[theorem]{Corollary}
\newtheorem{lemma}[theorem]{Lemma}

\newtheorem{propositionenglish}[theorem]{Proposition}

\theoremstyle{definition}

\numberwithin{equation}{section}
\title[Density of Ideals and the Topological Hilbert Nullstellensatz]
{Density of Ideals and the Topological Hilbert
Nullstellensatz in Hardy Spaces}
\author[S. Chen]{Shuyan Chen}
\address{\textnormal{Shuyan Chen}, School of Mathematical Sciences, Fudan University, 220 Handan Road, Shanghai 200433, China}
\email{sychen24@m.fudan.edu.cn}
\author[K. Guo]{Kunyu Guo}
\address{\textnormal{Kunyu Guo}, School of Mathematical Sciences, Fudan University, 220 Handan Road, Shanghai 200433, China}
\email{kyguo@fudan.edu.cn}
\author[K. Wang]{Kai Wang}
\address{\textnormal{Kai Wang}, School of Mathematical Sciences, Fudan University, 220 Handan Road, Shanghai 200433, China}
\email{kwang@fudan.edu.cn}
\date{}
\hypersetup{pdftitle={Density of Ideals in Hardy Spaces on Product Domains},pdfauthor={Shuyan Chen, Kunyu Guo, Kai Wang}}

\begin{document}

\begin{abstract}
We study the density of ideals in the Hardy space $H^2(\Omega)$,
where $\Omega$ is a finite product of bounded strongly pseudoconvex
domains with real-analytic boundaries.
We prove that an ideal of $A^\infty(\Omega)$ generated by finitely many
functions holomorphic on a neighborhood of $\overline{\Omega}$ is dense
in $H^2(\Omega)$ if and only if its generators have no common zero in
$\Omega$.
As a consequence, we settle the Douglas--Paulsen conjecture
for polydiscs and unit balls of arbitrary dimension.
\end{abstract}

\maketitle

\section{Introduction}\label{sec:introduction}\label{sec:main-results}

The study of topological modules over function algebras is an
important part of multivariable operator theory.
Douglas, Paulsen, Cowen, and others established the framework
of Hilbert modules to bring algebraic and geometric methods
into operator theory~\cite{CowenDouglas1978,DouglasPaulsen1989,DouglasPaulsenYan1989}.
A fundamental problem in Hilbert module theory is to describe
and classify submodules.

The structure of submodules is closely related to the geometry
of their zero varieties.
To study this relationship, the second author developed the
theory of characteristic spaces and applied it to algebraic
reduction, rigidity, and classification of submodules
\cite{Guo1999AlgebraicReduction,Guo1999Characteristic,
Guo2000Equivalence,Guo2002Codimension,GuoZheng2001}.
Douglas and Yan~\cite{DouglasYan1990} studied the rigidity of Hardy
submodules from a geometric point of view, while Putinar~\cite{Putinar1994Rigidity}
investigated the rigidity of Bergman submodules.
For further results and references, see
\cite{ChenDouglas1992,ChenGuo2003,DouglasWang2011,Putinar1991}.

An important concept underlying these studies is that of a
contracted ideal.
Let $A$ be a topological $\mathcal R$-module of holomorphic functions
on a domain $\Omega$, where $\mathcal R\subset A$ is a function algebra.
Following Douglas et al.~\cite{DouglasEtAl1995}, we call an ideal
$I$ in $\mathcal R$ \emph{contracted} if
\[
\overline I\cap\mathcal R=I,
\]
where $\overline I$ denotes the closure of $I$ in $A$.
Contracted ideals link the structure of closed submodules to that of
ideals in commutative algebras.
For analytic Hilbert modules on bounded domains $\Omega\subset\mathbb C^n$,
Douglas et al.~\cite[Theorem~2.7]{DouglasEtAl1995} proved that a polynomial
ideal $I$ is contracted if the zero set of every associated prime of $I$
meets $\Omega$. They conjectured the converse for $H^2(\mathbb D^n)$.

\begin{conjecture}[Douglas--Paulsen~\cite{DouglasEtAl1995}]
Let $I$ be an ideal in $\mathbb C[z_1,\ldots,z_n]$,
viewed as a subspace of $H^2(\mathbb D^n)$. Then
\[
\overline I\cap\mathbb C[z_1,\ldots,z_n]=I
\]
if and only if the zero set of every prime ideal associated to $I$
meets $\mathbb D^n$.
\end{conjecture}

Douglas et al.\ also considered more general domains
$\Omega\subset\mathbb C^n$ and verified the conjecture for ideals of
finite codimension~\cite[Corollary~2.8]{DouglasEtAl1995}.
Gelca~\cite{Gelca1995} proved the conjecture for $n=2$
and reduced the general case to the topological Hilbert Nullstellensatz,
namely, the following density problem.

\begin{densityproblem}
Let $f_1,\ldots,f_m$ be holomorphic on a neighborhood of $\overline\Omega$.
Is it true that
\[
\overline{f_1A^\infty(\Omega)+\cdots+f_mA^\infty(\Omega)}=H^2(\Omega)
\]
if and only if $f_1,\ldots,f_m$ have no common zero in $\Omega$?
\end{densityproblem}
Here $A^\infty(\Omega)$ is the algebra of holomorphic functions on
$\Omega$ that extend smoothly to a neighborhood of $\overline\Omega$.

The density of an ideal is intrinsically linked to its zero set.
For an ideal generated by a single function, the density problem
is the cyclicity problem for that function.
A function holomorphic in a neighborhood of the closed
polydisc is cyclic in the Hardy space if and only if it
has no zeros in the polydisc~\cite{Nikolski2012}.
Dan and the second author extended this result to the
infinite-dimensional setting~\cite{DanGuo2021}.
More recently, Mironov and Sampat~\cite{MironovSampat2025}
studied joint cyclicity of polynomial families in spaces of
holomorphic functions.
For ideals with several generators, Putinar and Salinas~\cite{PutinarSalinas1992}
studied the density problem in Bergman spaces.
Putinar~\cite{Putinar1994} and Amar~\cite{Amar} subsequently obtained
sufficient conditions for density
on bounded pseudoconvex domains with smooth boundary,
under additional geometric assumptions on the zero set.
Putinar also pointed out the difficulties in treating product
domains and ideals with singular zero sets.
For the Bergman space of the unit ball, Douglas, Tang, the third author,
and Yu~\cite[Appendix]{DouglasTangYu2016} characterized the closures
of certain polynomial ideals in terms of their zero sets.

Let $f=(f_1,\ldots,f_m)$ be a tuple of functions
holomorphic on an open neighborhood $U\subset\mathbb C^n$
of $\overline\Omega$.
We set
\[
Z(f)\coloneqq
\{z\in U:f_1(z)=\cdots=f_m(z)=0\}.
\]

Our main result gives a complete characterization of dense ideals
without any additional geometric assumptions on their zero sets.

\begin{theoremenglish}\label{thm:density}
Let $\Omega=\Omega_1\times\cdots\times\Omega_r\subset\mathbb C^n$,
where $n=n_1+\cdots+n_r$ and each $\Omega_j\subset\mathbb C^{n_j}$
is a bounded strongly pseudoconvex domain with real-analytic boundary.
Let $f=(f_1,\ldots,f_m)$, where each $f_\nu$ is holomorphic on
an open neighborhood $U\subset\mathbb C^n$ of $\overline\Omega$.
Then
\begin{equation}\label{eq:density-characterization}
\overline{f_1A^\infty(\Omega)+\cdots+f_mA^\infty(\Omega)}
=H^2(\Omega)
\end{equation}
if and only if $Z(f)\cap\Omega=\varnothing$.
\end{theoremenglish}

By Gelca's criterion~\cite[Theorem~1.3]{Gelca1995}, we settle the
Douglas--Paulsen conjecture for polydiscs and unit balls of arbitrary
dimension.

In fact, we prove a stronger approximation theorem.
This result is the key to the proof of
Theorem~\ref{thm:density} and is also of independent interest.
A function $g$ smooth in a neighborhood of a closed set $E$ is said to be
\emph{flat on $E$} if $D^\alpha g|_E=0$
for every multi-index $\alpha\in\mathbb N^{2n}$.
Here $D^\alpha$ denotes differentiation in the real coordinates
of $\mathbb C^n\cong\mathbb R^{2n}$.

\begin{theoremenglish}\label{thm:approximants}
Let $\Omega$ and $f=(f_1,\ldots,f_m)$ be as in Theorem~\ref{thm:density}.
Suppose that $Z(f)\cap\Omega=\varnothing$.
Then there exist a compact set $E$, with
\[
Z(f)\cap\overline\Omega\subset E\subset\partial\Omega,
\]
and functions
\begin{equation}\label{eq:approximant-ideal-representation}
G_\varepsilon
=\sum_{\nu=1}^m f_\nu a_{\varepsilon,\nu},
\qquad
a_{\varepsilon,\nu}\in A^\infty(\Omega),
\qquad \varepsilon>0,
\end{equation}
such that each $G_\varepsilon$
is flat on $E$ and extends holomorphically across every point
of $\partial\Omega\setminus E$.
For every $\varepsilon>0$, $|G_\varepsilon|\le1$ on $\Omega$.
As $\varepsilon\to0^+$,
\[
G_\varepsilon\longrightarrow1
\quad\text{uniformly on compact subsets of }\Omega.
\]
Moreover, $G_\varepsilon h\to h$ in $H^2(\Omega)$
for every $h\in H^2(\Omega)$.
\end{theoremenglish}

By Lemma~\ref{lem:flat-division}, the flatness of $G_\varepsilon$ on $E$
implies the representation~\eqref{eq:approximant-ideal-representation},
since $Z(f)\cap\overline\Omega\subset E$.

Our idea for proving Theorem~\ref{thm:approximants} is to construct
$G_\varepsilon$ in the form $G_\varepsilon=\exp(-\varepsilon F)$.
The proof thus reduces to finding a
holomorphic function $F$ with the properties stated in the following lemma.

\begin{lemma}\label{thm:barrier}
Let $\Omega$ and $f=(f_1,\ldots,f_m)$ be as in Theorem~\ref{thm:density}.
Suppose that $Z(f)\cap\Omega=\varnothing$ and
$Z(f)\cap\overline\Omega\ne\varnothing$.
Then there exist a compact set $E\subset\partial\Omega$ containing $Z(f)\cap\overline\Omega$,
a function $F\in\mathcal O(\Omega)$, and constants $c,\eta>0$
such that $F$ extends holomorphically across every point of
$\partial\Omega\setminus E$ and
\begin{equation}\label{eq:barrier-growth}
\operatorname{Re}F(z)\ge c\operatorname{dist}(z,E)^{-\eta}
\end{equation}
for all $z\in\overline\Omega\setminus E$.
Moreover, for every $\alpha\in\mathbb N^{2n}$, there exist constants $C_\alpha,N_\alpha>0$ such that
\begin{equation}\label{eq:barrier-derivatives}
|D ^\alpha F(z)|\le C_\alpha\operatorname{dist}(z,E)^{-N_\alpha}
\end{equation}
for all $z\in\overline\Omega\setminus E$.
\end{lemma}

In fact, we give an explicit construction of $F$.
Using tools from subanalytic geometry, we first cover
$Z(f)\cap\overline\Omega$ by finitely many families of
fibers parametrized by real-analytic manifolds
$M_i\subset\prod_{j\in J_i}\partial\Omega_j$. More precisely,
\[
Z(f)\cap\overline\Omega\subset E=\bigcup_i\ \bigcup_{a\in M_i}Z_a,
\qquad
Z_a=\{z\in\overline\Omega:z_j=a_j\text{ for all }j\in J_i\}.
\]
We then obtain $F$ by integrating over these manifolds.

This paper is organized as follows.
In Section~\ref{sec:main-proofs}, we use Lemma~\ref{thm:barrier}
to prove Theorems~\ref{thm:density}
and~\ref{thm:approximants}. Sections~\ref{sec:preliminary-estimates}
and~\ref{sec:barrier-proof} are devoted to the construction of the
function $F$ in Lemma~\ref{thm:barrier}.
In Section~\ref{sec:preliminary-estimates},
we establish the necessary local estimates, and in
Section~\ref{sec:barrier-proof}, we use them to estimate the integrals
and complete the proof of Lemma~\ref{thm:barrier}.
The \hyperref[sec:geometric-appendix]{Appendix} contains the results
from subanalytic geometry needed in these two sections.

\section{Proofs of the main theorems}\label{sec:main-proofs}

We first give the definition of $H^2(\Omega)$.
Set
\[
B\coloneqq\partial\Omega_1\times\cdots\times\partial\Omega_r,
\qquad
\sigma\coloneqq\sigma_1\otimes\cdots\otimes\sigma_r,
\]
where $\sigma_j$ denotes surface measure (i.e., $(2n_j-1)$-dimensional
Hausdorff measure) on $\partial\Omega_j$.
For an open set $U\subset\mathbb C^d$, we write $\mathcal O(U)$
for the space of holomorphic functions on $U$.
We write $C^\infty(\overline\Omega)$ for the space of functions
on $\overline\Omega$ that extend smoothly to a neighborhood
of $\overline\Omega$, so that
\[
A^\infty(\Omega)
\coloneqq
\mathcal O(\Omega)\cap C^\infty(\overline\Omega).
\]
Since $\Omega$ is a product of domains with smooth boundaries,
every function smooth up to $\partial\Omega$ belongs to
$C^\infty(\overline\Omega)$.
This follows by applying Seeley's extension theorem~\cite{Seeley1964}
in local coordinates.
The Hardy space on $\Omega$ is defined by
\[
H^2(\Omega)
=
\overline{A^\infty(\Omega)|_B}^{\,L^2(B,\sigma)}.
\]
By the boundary-value theory in each factor, we identify
$H^2(\Omega)$ with a space of holomorphic functions on $\Omega$;
see~\cite{Beatrous1983,Stein1972}.
We use the same notation for a function and its boundary values,
with $\|h\|_{H^2(\Omega)}^2=\int_B|h|^2\,d\sigma$.

\begin{lemma}\label{lem:flat-division}
Let $\Omega$ and $f=(f_1,\ldots,f_m)$ be as in Theorem~\ref{thm:density}.
If $G\in A^\infty(\Omega)$ is flat on $Z(f)\cap\overline\Omega$, then there exist $a_\nu\in A^\infty(\Omega)$, $1\le\nu\le m$, such that
\begin{equation}\label{eq:flat-division-representation}
 G=\sum_{\nu=1}^m f_\nu a_\nu.
\end{equation}
\end{lemma}

\begin{proof}
Set $S(z)=\sum_{\nu=1}^m|f_\nu(z)|^2$. On $\overline\Omega\setminus Z(f)$,
we have
\begin{equation}\label{eq:flat-division-smooth-representation}
G=\sum_{\nu=1}^m f_\nu b_\nu,
\qquad
b_\nu=\frac{\overline{f_\nu}G}{S}.
\end{equation}
If $Z(f)\cap\overline\Omega=\varnothing$, then clearly
$b_\nu\in C^\infty(\overline\Omega)$.
Otherwise, Theorem~\ref{thm:compact-lojasiewicz} gives
\begin{equation}\label{eq:flat-division-lower-bound}
S(z)\ge c\operatorname{dist}(z,Z(f)\cap\overline\Omega)^N,
\qquad z\in\overline\Omega,
\end{equation}
for some $c,N>0$.
Extend each $b_\nu$ by zero on $Z(f)\cap\overline\Omega$.
Since $G$ is flat on $Z(f)\cap\overline\Omega$, \eqref{eq:flat-division-lower-bound} and Leibniz's rule
show that $b_\nu\in C^\infty(\overline\Omega)$ and that
$b_\nu$ is flat on $Z(f)\cap\overline\Omega$.
By \cite[Theorem~3.2]{Nagel1974}, we have
\begin{equation}\label{eq:nagel-division-identity}
A^\infty(\Omega)\cap
\sum_{\nu=1}^m f_\nu C^\infty(\overline\Omega)
=
\sum_{\nu=1}^m f_\nu A^\infty(\Omega).
\end{equation}
Since $b_\nu\in C^\infty(\overline\Omega)$,
\eqref{eq:flat-division-smooth-representation} and \eqref{eq:nagel-division-identity}
yield \eqref{eq:flat-division-representation}.
\end{proof}

The use of \eqref{eq:nagel-division-identity} in the proof of
Lemma~\ref{lem:flat-division} is inspired by
Putinar~\cite[Lemma~1, (1)]{Putinar1994}, who employed the same identity
in his study of dense ideals on strongly pseudoconvex domains.

\begin{proof}[Proof of Theorem~\ref{thm:approximants}]
If $Z(f)\cap\overline\Omega=\varnothing$, we may take
$E=\varnothing$ and $G_\varepsilon\equiv1$; the representation
\eqref{eq:approximant-ideal-representation} then follows from
Lemma~\ref{lem:flat-division}.
We therefore assume that $Z(f)\cap\overline\Omega\ne\varnothing$.
Let $E$ and $F$ be given by Lemma~\ref{thm:barrier}, and define
\[
G_\varepsilon(z)=\exp(-\varepsilon F(z)),\qquad\varepsilon>0.
\]
Since $\operatorname{Re}F\ge0$, we have $|G_\varepsilon|\le1$ on
$\Omega$, and $G_\varepsilon\to1$ uniformly on compact subsets of
$\Omega$ as $\varepsilon\to0^+$.

By \eqref{eq:barrier-growth} and \eqref{eq:barrier-derivatives},
it is easy to verify that, after extension by zero on $E$,
$G_\varepsilon\in A^\infty(\Omega)$ and is flat on $E$.
The holomorphic extension of $F$ across $\partial\Omega\setminus E$
gives the same property for $G_\varepsilon$.
Since $Z(f)\cap\overline\Omega\subset E$, Lemma~\ref{lem:flat-division}
yields \eqref{eq:approximant-ideal-representation}.

It remains to prove that $G_\varepsilon h\to h$ in $H^2(\Omega)$.
Since the reproducing kernels span a dense subspace of $H^2(\Omega)$,
the bound $|G_\varepsilon|\le1$ and the local uniform convergence
imply $G_\varepsilon\rightharpoonup1$ in $H^2(\Omega)$.
Using $|G_\varepsilon|\le1$ on $B$, we obtain
\[
\|G_\varepsilon-1\|_{H^2(\Omega)}^2
\!=\!\|G_\varepsilon\|_{H^2(\Omega)}^2
-2\operatorname{Re}\langle G_\varepsilon,1\rangle_{H^2(\Omega)}
\!+\!\|1\|_{H^2(\Omega)}^2
\!\le\!2\operatorname{Re}\langle1-G_\varepsilon,1\rangle_{H^2(\Omega)}
\longrightarrow0.
\]
Consequently, for every $a\in A^\infty(\Omega)$,
\[
\|(G_\varepsilon-1)a\|_{H^2(\Omega)}
\le\|a\|_{L^\infty(B)}
\|G_\varepsilon-1\|_{H^2(\Omega)}\longrightarrow0.
\]
By the density of $A^\infty(\Omega)$ in $H^2(\Omega)$, we have
$G_\varepsilon h\to h$ in $H^2(\Omega)$ for every $h\in H^2(\Omega)$.
\end{proof}

\begin{proof}[Proof of Theorem~\ref{thm:density}]
For necessity, note that point evaluations are continuous on $H^2(\Omega)$.
For sufficiency, suppose that $Z(f)\cap\Omega=\varnothing$.
By Theorem~\ref{thm:approximants}, for every $h\in A^\infty(\Omega)$,
\[
G_\varepsilon h=\sum_{\nu=1}^m f_\nu(a_{\varepsilon,\nu}h)
\longrightarrow h\quad\text{in }H^2(\Omega).
\]
Since $a_{\varepsilon,\nu}h\in A^\infty(\Omega)$,
\eqref{eq:density-characterization} follows from the density of
$A^\infty(\Omega)$ in $H^2(\Omega)$.
\end{proof}

\section{Some preliminary estimates}\label{sec:preliminary-estimates}

In this section, we establish several estimates needed
for the construction in Section~\ref{sec:barrier-proof}.

For each $j$, fix a real-analytic strictly plurisubharmonic
defining function $\rho_j$ on an open neighborhood $U_j$
of $\partial\Omega_j$~\cite{Putinar1994}, so that
\begin{equation}\label{eq:factor-defining-functions}
\Omega_j\cap U_j=\{z_j\in U_j:\rho_j(z_j)<0\},\qquad
\partial\Omega_j=\{z_j\in U_j:\rho_j(z_j)=0\},
\end{equation}
with $d\rho_j\ne0$ on $\partial\Omega_j$.
Here $d$ denotes the real differential.

We introduce parameter manifolds and weights for the integral
construction below.
For a nonempty set $J\subset\{1,\ldots,r\}$, consider pairs $(M,\lambda)$,
where $\lambda=(\lambda_j)_{j\in J}$, satisfying the following conditions:
\begin{subequations}\label{eq:parameter-conditions}
\begin{enumerate}[label=(\theparentequation\alph*),ref=\theparentequation\alph*,
  leftmargin=4.8em,labelsep=0.8em,itemsep=3pt,topsep=5pt]
\item\label{eq:parameter-geometry}
$M$ is a bounded, locally closed, globally subanalytic embedded real-analytic submanifold of $\prod_{j\in J}\partial\Omega_j$.
\item\label{eq:parameter-weights}
Each component $\lambda_j:M\to(0,1]$, $j\in J$, is real-analytic and globally subanalytic,
and for every $a\in M$ and $v=(v_j)_{j\in J}\in T_aM$, we have
\[
\sum_{j\in J}\lambda_j(a)=1,\qquad
\sum_{j\in J}\lambda_j(a)\partial\rho_j(a_j)[v_j]=0.
\]
\end{enumerate}
\end{subequations}
Here $T_aM$ denotes the real tangent space of $M$ at $a$.
Such a manifold $M$ is called an \emph{interpolation manifold}~\cite{JimboSakai1987}.
We write $C^\omega$ for the class of real-analytic functions.

\begin{lemma}\label{lem:supports}
Let $D\subset\mathbb C^d$ be a bounded connected strongly pseudoconvex domain with real-analytic boundary.
Let $\rho$ be a real-analytic defining function for $D$.
Then there exist open neighborhoods $W$ of $\partial D$ and $U$ of $\overline D$,
and a function $q=q(a,z)\in C^\omega(W\times U)$ such that
$q(a,\cdot)\in\mathcal O(U)$ for every $a\in W$.
The function $q$ also satisfies
\begin{equation}\label{eq:support-diagonal-properties}
q(a,a)=0,\qquad \left.d _zq(a,z)\right|_{z=a}=-\partial\rho(a)
\end{equation}
for every $a\in\partial D$.
Moreover, there is a constant $c>0$ such that
\begin{equation}\label{eq:support-quadratic-bound}
\operatorname{Re}q(a,z)\ge c|z-a|^2
\end{equation}
for all $a\in\partial D$ and $z\in\overline D$.
\end{lemma}

\begin{proof}
Following~\cite[\S3.3]{Rudin1978}, we apply the real-analytic
Forn{\ae}ss embedding theorem
\cite[Theorem~1, $k=\omega$]{Forstneric2026} to $D$.
It gives a holomorphic embedding
$\Phi:U\to\mathbb C^N$ of a neighborhood $U$ of $\overline D$
and a bounded strongly convex domain $D'$ with real-analytic boundary such that
$\Phi(D)=\Phi(U)\cap D'$ and $\Phi$ intersects $\partial D'$
transversely along $\partial D$.
Let $r$ be a real-analytic defining function for $D'$.
By transversality, $d(r\circ\Phi)\ne0$ on $\partial D$.
Thus $\widetilde\rho\coloneqq r\circ\Phi$ defines $D$ near $\partial D$.

Since $\rho$ and $\widetilde\rho$ both define $D$, at each point of $\partial D$
the real gradient $\nabla\rho$ is a positive scalar multiple of
$\nabla\widetilde\rho$.
Hence, after shrinking a neighborhood $W\subset U$ of $\partial D$, the function
\[
h(a)\coloneqq
\frac{\nabla\rho(a)\cdot\nabla\widetilde\rho(a)}
{|\nabla\widetilde\rho(a)|^2},\qquad a\in W,
\]
is positive and real-analytic.
On $\partial D$, we have $\partial\rho=h\,\partial\widetilde\rho$.
Define
\begin{equation}\label{eq:support-kernel}
q(a,z)=h(a)\,\partial r(\Phi(a))\cdot
\bigl(\Phi(a)-\Phi(z)\bigr),
\qquad (a,z)\in W\times U.
\end{equation}
Then $q$ is real-analytic, holomorphic in $z$, and satisfies
\eqref{eq:support-diagonal-properties}.
By \cite[Lemma~2.1]{Rudin1978}, there exists
$c_0>0$ such that
\[
\operatorname{Re}\bigl[\partial r(\Phi(a))\cdot
\bigl(\Phi(a)-\Phi(z)\bigr)\bigr]
\ge c_0|\Phi(a)-\Phi(z)|^2,
\qquad a\in\partial D,\quad z\in\overline D.
\]
Set $m\coloneqq\min_{a\in\partial D}h(a)>0$. Then
\[
\operatorname{Re}q(a,z)
\ge mc_0|\Phi(a)-\Phi(z)|^2
\ge c_2|a-z|^2,
\qquad a\in\partial D,\quad z\in\overline D.
\]
The last inequality follows from compactness and the fact that
$\Phi$ is an embedding on a neighborhood of $\overline D$.
\end{proof}

We apply Lemma~\ref{lem:supports} to each factor $\Omega_j$ to obtain
\begin{equation}\label{eq:factor-support-kernels}
W_j^q\supset\partial\Omega_j,\qquad
U_j^q\supset\overline\Omega_j,\qquad
q_j\in C^\omega(W_j^q\times U_j^q).
\end{equation}
Each $q_j$ satisfies the conclusions of Lemma~\ref{lem:supports}
for $(\Omega_j,\rho_j)$.

In the following lemmas, whenever local coordinates on a tangent space $T_aM$
are used, we identify it with $\mathbb R^d$ by a linear isometry, where
$d=\dim_{\mathbb R}M$.

\begin{lemma}\label{lem:stationary}
Let $\Omega$ be as in Theorem~\ref{thm:density}.
Let $(M,\lambda)$ satisfy \eqref{eq:parameter-conditions}, with $M\subset\prod_{j\in J}\partial\Omega_j$ and $\lambda=(\lambda_j)_{j\in J}$. Define
\begin{equation}\label{eq:phase-definition}
q_a(z)\coloneqq \sum_{j\in J}\lambda_j(a)q_j(a_j,z_j),
\qquad a\in M,\quad z=(z_1,\ldots,z_r)\in\prod_{j=1}^r U_j^q.
\end{equation}
The function $q_a(z)$ depends only on $z_J=(z_j)_{j\in J}$, where $z_j\in\mathbb C^{n_j}$.
We therefore also view $q_a$ as a function on $\prod_{j\in J}U_j^q$.
Then, for every $x\in M$,
\begin{equation}\label{eq:phase-diagonal}
q_x(x)=0,\qquad
\left.d _a[q_a(x)]\right|_{a=x}=0.
\end{equation}
Moreover, there is a constant $c>0$ such that
\begin{equation}\label{eq:phase-lower-bound}
\operatorname{Re}q_a(z)
\ge c\sum_{j\in J}\lambda_j(a)|z_j-a_j|^2
\end{equation}
for all $a\in M$ and $z\in\overline\Omega$.
If $d=\dim_{\mathbb R}M>0$, for each $x\in M$ choose a local real-analytic parametrization $\psi_x$ satisfying
\begin{equation}\label{eq:phase-normalized-chart}
\psi_x(0)=x,\qquad
|d \psi_x(0)\xi|=|\xi|
\end{equation}
for all $\xi\in\mathbb R^d$, and set
\begin{equation}\label{eq:phase-hessian-definition}
H_0(x)
\coloneqq 
\left.D _u^2[q_{\psi_x(u)}(x)]\right|_{u=0},
\qquad
\lambda_{\min}(x)\coloneqq \min_{j\in J}\lambda_j(x).
\end{equation}
Then $H_0(x)$ is complex symmetric and satisfies
\begin{equation}\label{eq:phase-hessian-lower}
\operatorname{Re}H_0(x)\ge c\lambda_{\min}(x)I.
\end{equation}
Here, $\operatorname{Re}H=(H+H^*)/2$.
If another parametrization satisfying \eqref{eq:phase-normalized-chart} is chosen, $H_0(x)$ in \eqref{eq:phase-hessian-definition} is replaced by $Q^TH_0(x)Q$ for some orthogonal matrix $Q$.
\end{lemma}

\begin{proof}
Set $c=\min_{j\in J}c_j$.
The identity $q_x(x)=0$ and \eqref{eq:phase-lower-bound} follow
from Lemma~\ref{lem:supports}.
Differentiating $q_j(a_j,a_j)=0$ and using
\eqref{eq:support-diagonal-properties} and \eqref{eq:parameter-weights} gives
\[
\left.d_a[q_a(x)]\right|_{a=x}[v]
=\sum_{j\in J}\lambda_j(x)\partial\rho_j(x_j)[v_j]=0,
\qquad v\in T_xM.
\]
To obtain \eqref{eq:phase-normalized-chart}, choose a local real-analytic
parametrization $\varphi$ with $\varphi(0)=x$ and set
$A=d\varphi(0):\mathbb R^d\to T_xM$.
Since $A$ is injective, the matrix $G=A^TA$ is positive definite.
Define $\psi_x(u)=\varphi(G^{-1/2}u)$ for $u$ near $0$.
Then $\psi_x(0)=x$ and
\[
(d\psi_x(0))^T d\psi_x(0)
=G^{-1/2}A^TAG^{-1/2}=I.
\]
Hence \eqref{eq:phase-normalized-chart} holds.

For $d>0$ and $\xi\in\mathbb R^d$, Taylor's formula gives
\[
\frac12\xi^T\operatorname{Re}H_0(x)\xi
=\lim_{s\to0}\frac{\operatorname{Re}q_{\psi_x(s\xi)}(x)}{s^2}.
\]
By \eqref{eq:phase-lower-bound} and
\eqref{eq:phase-normalized-chart},
\[
\frac12\xi^T\operatorname{Re}H_0(x)\xi
\ge c\sum_{j\in J}\lambda_j(x)|(d\psi_x(0)\xi)_j|^2
\ge c\lambda_{\min}(x)|\xi|^2.
\]
This proves \eqref{eq:phase-hessian-lower}.

Let $\widehat\psi_x$ be another parametrization satisfying
\eqref{eq:phase-normalized-chart}.
Set $\theta=\psi_x^{-1}\circ\widehat\psi_x$ and $Q=d\theta(0)$.
Since $d\widehat\psi_x(0)=d\psi_x(0)Q$,
\eqref{eq:phase-normalized-chart} gives $Q^TQ=I$.
Set $f(u)=q_{\psi_x(u)}(x)$, so that
$q_{\widehat\psi_x(u)}(x)=f(\theta(u))$ and
$df(0)=0$ by \eqref{eq:phase-diagonal}.
For $\xi,\eta\in\mathbb R^d$, differentiating twice gives
\[
D^2(f\circ\theta)(0)[\xi,\eta]
=D^2f(0)[Q\xi,Q\eta]
+df(0)\bigl[D^2\theta(0)[\xi,\eta]\bigr]
=\xi^TQ^TH_0(x)Q\eta.
\]
Hence
\[
\widehat H_0(x)
\coloneqq\left.D_u^2[q_{\widehat\psi_x(u)}(x)]\right|_{u=0}
=Q^TH_0(x)Q.
\]
\end{proof}

We write $\mathcal H^d$ for $d$-dimensional Hausdorff measure, normalized to agree with Lebesgue measure on $\mathbb R^d$, and take $\mathcal H^0$ to be counting measure.

Let $H$ be a complex symmetric matrix with $\operatorname{Re}H>0$.
Define
\begin{equation}\label{eq:uniform-determinant-definition}
\Delta(H)\coloneqq\exp\left(\frac12\operatorname{tr}\operatorname{Log}H\right),
\end{equation}
where $\operatorname{Log}$ is the principal matrix logarithm.

Fix a parameter pair $(M,\lambda)$ satisfying
\eqref{eq:parameter-conditions}.
Assume $M\subset\prod_{j\in J}\partial\Omega_j$ and
$d\coloneqq\dim_{\mathbb R}M>0$.
Set
\[
g(a)\coloneqq\Delta(H_0(a)),\qquad a\in M.
\]
By Lemma~\ref{lem:stationary}, $g$ is independent of the choice
of local parametrization satisfying
\eqref{eq:phase-normalized-chart}.

Set $V_J\coloneqq\prod_{j\in J}\mathbb C^{n_j}$ and let
$P_a:V_J\longrightarrow T_aM$ be the real orthogonal projection.
Let $\psi_a$ be the local inverse of $y\mapsto P_a(y-a)$ near $a$,
and write
\begin{equation}\label{eq:uniform-graph-definition}
\psi_a(u)=a+u+v_a(u),\qquad
v_a(u)\in(T_aM)^\perp,\qquad v_a(0)=dv_a(0)=0.
\end{equation}
Let
\begin{equation}\label{eq:uniform-surface-jacobian}
J_a(u)\coloneqq\sqrt{\det((d\psi_a(u))^Td\psi_a(u))},
\qquad d\mathcal H^d(\psi_a(u))=J_a(u)\,du,
\end{equation}
and set
\begin{equation}\label{eq:uniform-local-data}
\mathsf H_a(w)\coloneqq
\left.D_u^2[q_{\psi_a(u)}(w)]\right|_{u=0},
\qquad b_a(u)\coloneqq g(\psi_a(u))J_a(u).
\end{equation}
Thus $\mathsf H_a(a)=H_0(a)$ and $b_a(0)=g(a)$.

\begin{lemma}\label{lem:uniform-estimates}
Let $\Omega$ be as in Theorem~\ref{thm:density}.
Let $(M,\lambda)$ satisfy \eqref{eq:parameter-conditions}, with $M\subset\prod_{j\in J}\partial\Omega_j$ and $\lambda=(\lambda_j)_{j\in J}$.
Then there exists a globally subanalytic $1$-Lipschitz function
$t:V_J\to[0,1]$, vanishing precisely on $B_M\coloneqq\overline M\setminus M$,
such that the following hold for every $a\in M$.
\begin{enumerate}[label=\textup{(\roman*)},ref=(\roman*)]
\item\label{item:uniform-graph-control}
The parametrization $\psi_a$ extends real-analytically to
$\{u\in T_aM:|u|<8t(a)\}$ with $\|dv_a(u)\|\le1/4$.
Moreover,
\begin{equation}\label{eq:uniform-graph-cover}
M\cap B(a,4t(a))\subset
\psi_a\bigl(\{u\in T_aM:|u|<8t(a)\}\bigr).
\end{equation}
The map $(a,u)\mapsto\psi_a(u)$ is globally subanalytic on
$\{(a,u)\in TM:|u|<8t(a)\}$.

\item\label{item:uniform-hessian-control}
We have $\lambda_{\min}(a)\ge t(a)$, and for every $w\in V_J$ with $|w-a|<8t(a)$,
\begin{equation}\label{eq:uniform-hessian-control}
\operatorname{Re}\mathsf H_a(w)\ge t(a)I,
\qquad
\left|\frac{g(a)}{\Delta(\mathsf H_a(w))}-1\right|\le\frac14.
\end{equation}

\item\label{item:uniform-local-control}
For every $u\in T_aM$ and $w\in V_J$ with $|u|<8t(a)$ and $|w-a|<8t(a)$,
\begin{equation}\label{eq:uniform-local-control}
|b_a(u)|+|d_ub_a(u)|
+\|D_u^3[q_{\psi_a(u)}(w)]\|\le t(a)^{-1}.
\end{equation}
\end{enumerate}
\end{lemma}

\begin{proof}
We first show that $\Delta$ is real-analytic and semialgebraic
and that $(a,w)\mapsto q_a(w)$ is globally subanalytic on $M\times K$
for a suitable compact set $K$.
We also construct the local parametrizations $\psi_a$.

The eigenvalues of a complex symmetric matrix $H$ with
$\operatorname{Re}H>0$ lie in the open right half-plane, and
$\Delta(H)$ is the product of their principal square roots,
counted with multiplicity. In particular, $\Delta$ is real-analytic
and semialgebraic: its graph can be described using the eigenvalues
and their square roots as auxiliary variables.

Choose a compact semialgebraic set $K$ such that
\[
\prod_{j\in J}\overline\Omega_j
\subset\operatorname{int}K
\subset K\subset\prod_{j\in J}U_j^q.
\]
For each $j\in J$, the function
$(a,w)\mapsto q_j(a_j,w_j)$ is real-analytic near the compact set
\[
\left(\prod_{k\in J}\partial\Omega_k\right)\times K
\]
by \eqref{eq:factor-support-kernels}.
It is therefore globally subanalytic on this compact set.
Since each $\lambda_j$ is globally subanalytic,
\eqref{eq:phase-definition} shows that
$(a,w)\mapsto q_a(w)$ is globally subanalytic on $M\times K$.

For each $a\in M$, set $F_a(y)=P_a(y-a)$ for $y\in M$.
Then $dF_a(a)$ is the identity on $T_aM$.
By the inverse function theorem, the local inverse $\psi_a$
in \eqref{eq:uniform-graph-definition} exists.

Since $M$ is bounded and locally closed,
$B_M=\overline M\setminus M$ is compact.
For each $a\in M$, let $\mathcal R_a$ consist of all
$r\in(0,1/64]$ such that
\begin{equation}\label{eq:uniform-admissible-radii}
\left\{
\begin{aligned}
&B(a,8r)\subset\operatorname{int}K,\\
&r\le\operatorname{dist}(a,B_M)/64
   \quad\text{if }B_M\ne\varnothing,\\
&F_a|_{M\cap B(a,16r)}\text{ is injective},\\
&\psi_a\text{ has a real-analytic extension to }
 \{u\in T_aM:|u|<8r\}\text{ with values in }M,\\[2pt]
&\lambda_{\min}(a)\ge r,\quad
 \|dv_a(u)\|\le1/4,
 \quad u\in T_aM,\ |u|<8r,\\[2pt]
&\operatorname{Re}\mathsf H_a(w)\ge rI,\quad
 \left|\dfrac{g(a)}{\Delta(\mathsf H_a(w))}-1\right|
 \le\dfrac14,
 \quad w\in V_J,\ |w-a|<8r,\\[2pt]
&|b_a(u)|+|d_ub_a(u)|
 +\|D_u^3[q_{\psi_a(u)}(w)]\|\le r^{-1},\\
&\hspace{35mm}
 u\in T_aM,\ w\in V_J,\ |u|,|w-a|<8r.
\end{aligned}
\right.
\end{equation}
By \eqref{eq:uniform-admissible-radii}, if $r\in\mathcal R_a$
and $0<r'\le r$, then $r'\in\mathcal R_a$.

We next show that each $a_0\in M$ has a neighborhood $U_0$
in $M$ and a constant $r_0>0$ such that
\begin{equation}\label{eq:uniform-common-radius}
r_0\in\mathcal R_a,\qquad a\in U_0.
\end{equation}
Fix $a_0\in M$.
Choose local orthonormal coordinates on $T_aM$ that depend
real-analytically on $a$ near $a_0$.
The real-analytic inverse function theorem with parameters
gives $U_0$ and $\eta>0$ such that
$(a,u)\mapsto\psi_a(u)$ is real-analytic for $a\in U_0$,
$u\in T_aM$ and $|u|<\eta$.
With respect to these orthonormal bases, the matrix entries of
\[
H_0(a)=\left.D_u^2[q_{\psi_a(u)}(a)]\right|_{u=0}
\]
are real-analytic in $a\in U_0$.
Since $\Delta$ is real-analytic, $g(a)=\Delta(H_0(a))$ is
real-analytic on $U_0$.
Since $a_0\in M$ was arbitrary, $g$ is real-analytic on $M$.

For every $a\in U_0$, we have
\begin{equation}\label{eq:uniform-local-inverse-right}
F_a(\psi_a(u))=u,\qquad
u\in T_aM,\quad |u|<\eta,
\end{equation}
and
\begin{equation}\label{eq:uniform-local-inverse-left}
\psi_a(F_a(y))=y,\qquad
y\in M\cap B(a,\eta).
\end{equation}
Shrink $U_0$ and $\eta$ so that, for every $a\in U_0$,
\begin{equation}\label{eq:uniform-local-domain}
B(a,\eta)\subset\operatorname{int}K.
\end{equation}
If $B_M\ne\varnothing$, we also require
\begin{equation}\label{eq:uniform-local-boundary-distance}
\eta\le\frac14\operatorname{dist}(a,B_M),
\qquad a\in U_0.
\end{equation}

The maps $(a,u)\mapsto d_uv_a(u)$ and
$(a,w)\mapsto\mathsf H_a(w)$ are continuous.
We have $dv_a(0)=0$, $\mathsf H_a(a)=H_0(a)$
and $g(a)=\Delta(H_0(a))$.
By continuity and \eqref{eq:phase-hessian-lower},
we can shrink $U_0$ and $\eta$ and choose $\mu>0$ such that
\begin{equation}\label{eq:uniform-local-positivity}
\begin{gathered}
\lambda_{\min}(a)\ge\mu,\qquad
\|dv_a(u)\|\le1/4,\\
\operatorname{Re}\mathsf H_a(w)\ge\mu I,\qquad
\left|\frac{g(a)}{\Delta(\mathsf H_a(w))}-1\right|
\le\frac14,
\end{gathered}
\end{equation}
for all $a\in U_0$, $u\in T_aM$ with $|u|<\eta$
and $w\in V_J$ with $|w-a|<\eta$.

Similarly, $b_a(u)$ and its first $u$-derivative are
continuous in $(a,u)$.
The third $u$-derivative of $q_{\psi_a(u)}(w)$ is continuous
in $(a,u,w)$.
After shrinking $U_0$ and $\eta$, we can choose $C>0$ such that
\begin{equation}\label{eq:uniform-local-bounds}
|b_a(u)|+|d_ub_a(u)|
+\|D_u^3[q_{\psi_a(u)}(w)]\|\le C,
\end{equation}
for all $a$, $u$ and $w$ as above.
Choose
\[
0<r_0\le\min\{1/64,\eta/16,\mu,C^{-1}\}.
\]
Then \eqref{eq:uniform-local-inverse-right}--
\eqref{eq:uniform-local-bounds} give
\eqref{eq:uniform-common-radius}.
Thus each $\mathcal R_a$ is a nonempty interval with
left endpoint $0$.

We now show that
\begin{equation}\label{eq:uniform-admissible-pairs}
\{(a,r):a\in M,\ r\in\mathcal R_a\}
\end{equation}
is globally subanalytic.

By Proposition~\ref{prop:definable-calculus},
$M$, $TM$ and the map $(a,y)\mapsto P_a(y-a)$ are
globally subanalytic.
Let $\mathcal A\subset M\times(0,1/64]$ consist of the
pairs $(a,r)$ with the following properties.
The map $F_a$ is injective on $M\cap B(a,16r)$.
For every $u\in T_aM$ with $|u|<8r$, there is a point
$y\in M\cap B(a,16r)$ such that $P_a(y-a)=u$.
At each such point, the map
\[
P_a|_{T_yM}:T_yM\to T_aM
\]
is invertible.
The set $\mathcal A$ is globally subanalytic by
Proposition~\ref{prop:definable-calculus}.

If $r\in\mathcal R_a$, then
$F_a(\psi_a(u))=u$ for $|u|<8r$ by real analyticity.
Moreover, since $v_a(0)=0$ and $\|dv_a(u)\|\le1/4$,
we have $|v_a(u)|\le|u|/4$, and hence
\[
|\psi_a(u)-a|
\le |u|+|v_a(u)|
\le\frac54|u|<10r.
\]
Differentiating $F_a(\psi_a(u))=u$ shows that
$P_a|_{T_{\psi_a(u)}M}$ is invertible.
Consequently, $(a,r)\in\mathcal A$.

For $(a,r)\in\mathcal A$, the following conditions
determine a unique point $y$:
\begin{equation}\label{eq:uniform-inverse-relation}
\begin{gathered}
(a,r)\in\mathcal A,\qquad
u\in T_aM,\quad |u|<8r,\\
P_a(y-a)=u,\qquad y\in M\cap B(a,16r).
\end{gathered}
\end{equation}
By the real-analytic inverse function theorem,
\eqref{eq:uniform-inverse-relation} defines a
real-analytic extension of $\psi_a$ to
$\{u\in T_aM:|u|<8r\}$.
Since the relation in \eqref{eq:uniform-inverse-relation}
is globally subanalytic, the inverse map
$(a,r,u)\mapsto\psi_a(u)$ is globally subanalytic.

We can choose real-analytic, globally subanalytic orthonormal
bases of $T_aM$ on a finite open cover of $M$.
Implicit differentiation of
\eqref{eq:uniform-inverse-relation} gives globally
subanalytic $u$-derivatives of $\psi_a$.

Since $(b,w)\mapsto q_b(w)$ is globally subanalytic on $M\times K$,
each entry of
\[
H_0(a)=\left.D_u^2[q_{\psi_a(u)}(a)]\right|_{u=0}
\]
with respect to these orthonormal bases, viewed as a function on
$\mathcal A$ independent of $r$, is globally subanalytic.
The semialgebraicity of $\Delta$ implies that
$(a,r)\mapsto\Delta(H_0(a))$ is globally subanalytic on $\mathcal A$.
For every $a\in M$, there exists $r>0$ such that
$(a,r)\in\mathcal A$.
The value $\Delta(H_0(a))$ is independent of $r$
and of the chosen orthonormal basis.
The graph of $g$ is the image of the globally subanalytic set
\[
\{(a,r,\zeta):(a,r)\in\mathcal A,\ \zeta=\Delta(H_0(a))\}
\]
under the coordinate projection $(a,r,\zeta)\mapsto(a,\zeta)$.
Hence $g$ is globally subanalytic on $M$.

Consequently, the functions in
\eqref{eq:uniform-graph-definition}--
\eqref{eq:uniform-local-data} and the $u$-derivatives
required in \eqref{eq:uniform-admissible-radii}
are globally subanalytic.
Here $(a,r)\in\mathcal A$, $u\in T_aM$ with $|u|<8r$,
and $w\in K$.
All conditions in \eqref{eq:uniform-admissible-radii}
can thus be expressed using globally subanalytic functions
and quantifiers over real variables.
By Proposition~\ref{prop:definable-calculus},
\eqref{eq:uniform-admissible-pairs}
is globally subanalytic.

We finally construct $t$ satisfying
\textup{\ref{item:uniform-graph-control}--\ref{item:uniform-local-control}}.
Set
\[
R(a)\coloneqq\frac12\sup\mathcal R_a.
\]
Then $R(a)\in\mathcal R_a$, and $R$ is globally
subanalytic by Proposition~\ref{prop:definable-calculus}.
Define
\begin{equation}\label{eq:uniform-distance-definition}
t(w)\coloneqq
\min\left\{1,\inf_{a\in M}\bigl(R(a)+|w-a|\bigr)\right\},
\qquad w\in V_J.
\end{equation}
The function $t$ is globally subanalytic by
Proposition~\ref{prop:definable-calculus}.
Each function $w\mapsto R(a)+|w-a|$ is $1$-Lipschitz,
so $t$ is also $1$-Lipschitz.

Fix $a_0\in M$ and take $U_0,r_0$ from
\eqref{eq:uniform-common-radius}.
Then $R(a)\ge r_0/2$ for every $a\in U_0$.
Choose $\delta>0$ such that
$M\cap B(a_0,\delta)\subset U_0$.
By \eqref{eq:uniform-distance-definition},
\[
t(a_0)\ge\min\{1,r_0/2,\delta\}>0.
\]
Thus $t>0$ on $M$.

We now show that $t^{-1}(0)=B_M$.
If $t(w)=0$, choose $a_k\in M$ such that
$R(a_k)+|w-a_k|\to0$.
Then $a_k\to w$, so $w\in\overline M$.
Since $t>0$ on $M$, we have $w\in B_M$.
Conversely, let $w\in B_M$ and choose $a_k\in M$
with $a_k\to w$.
Since $R(a_k)\in\mathcal R_{a_k}$,
\eqref{eq:uniform-admissible-radii} gives
\[
R(a_k)
\le\frac{\operatorname{dist}(a_k,B_M)}{64}
\le\frac{|a_k-w|}{64}.
\]
Hence \eqref{eq:uniform-distance-definition} gives
\[
0\le t(w)\le R(a_k)+|w-a_k|
\le\frac{65}{64}|w-a_k|\longrightarrow0.
\]
Therefore $t^{-1}(0)=B_M$.

Finally, $0<t(a)\le R(a)$ and $R(a)\in\mathcal R_a$
imply $t(a)\in\mathcal R_a$ for every $a\in M$.
Set $r=t(a)$ in \eqref{eq:uniform-inverse-relation}.
For $y\in M\cap B(a,4t(a))$, take $u=P_a(y-a)$.
Then $|u|\le|y-a|<4t(a)<8t(a)$.
By uniqueness, $\psi_a(u)=y$, which proves
\eqref{eq:uniform-graph-cover}.

Let
\[
\mathcal D\coloneqq
\{(a,u)\in TM:|u|<8t(a)\}
\]
be the domain of $(a,u)\mapsto\psi_a(u)$.
Write
\[
\mathcal G\coloneqq
\{(a,u,y):(a,u)\in\mathcal D,\ y=\psi_a(u)\}
\]
for its graph.
Since $t$ is globally subanalytic, $\mathcal D$ is
globally subanalytic.
By \eqref{eq:uniform-inverse-relation} with $r=t(a)$
and Proposition~\ref{prop:definable-calculus},
$\mathcal G$ is also globally subanalytic.
Thus $(a,u)\mapsto\psi_a(u)$ is globally subanalytic
on $\mathcal D$.
The remaining assertions follow from
$t(a)\in\mathcal R_a$ and
\eqref{eq:uniform-admissible-radii}.
\end{proof}

\section{Proof of Lemma~\ref{thm:barrier}}\label{sec:barrier-proof}

In this section, we turn to the construction of the compact set $E$ and the
function $F$ needed for Lemma~\ref{thm:barrier}. The construction of $E$ relies
on Lemma~\ref{lem:compact-fibers}, whose proof is deferred to
Appendix~\ref{sec:compact-fiber-proof}. We then construct $F$ from integrals
over manifolds, using the properties established in
Propositions~\ref{prop:stratum-extension} and~\ref{prop:stratum-barrier}.

We may assume that $\operatorname{diam}\overline\Omega\le1$.
Fix a pair $(M,\lambda)$ satisfying \eqref{eq:parameter-conditions},
with $M\subset\prod_{j\in J}\partial\Omega_j$.
For $a\in M$, set
\begin{equation}\label{eq:completion-fiber-definition}
Z_a\coloneqq \{z\in\overline\Omega:z_j=a_j\text{ for all }j\in J\}.
\end{equation}
Define
\begin{equation}\label{eq:parameter-weight-graph}
\Gamma_{M,\lambda}\coloneqq \{(a,\lambda(a)):a\in M\},
\end{equation}
and write $\Gamma=\Gamma_{M,\lambda}$ when the pair is fixed.
For $(b,\mu)\in\overline\Gamma$, define
\begin{equation}\label{eq:completed-fiber-definitions}
Z_{b,\mu}\coloneqq \left\{z\in\overline\Omega:
 \sum_{j\in J}\mu_j|z_j-b_j|^2=0\right\},
\qquad
E_\Gamma\coloneqq \bigcup_{(b,\mu)\in\overline\Gamma}Z_{b,\mu},
\end{equation}
where $\overline\Gamma$ denotes the closure of $\Gamma$ in
$\bigl(\prod_{j\in J}\mathbb C^{n_j}\bigr)\times\mathbb R^J$.

\begin{lemma}
\label{lem:compact-fibers}
Let $\Omega$ and $f=(f_1,\ldots,f_m)$ be as in Theorem~\ref{thm:density}.
Suppose $Z(f)\cap\Omega=\varnothing$ and $Z(f)\cap\overline\Omega\ne\varnothing$.
Then there are finitely many pairs $(M_i,\lambda_i)$ satisfying
\eqref{eq:parameter-conditions} and a compact globally subanalytic set
$E\subset\partial\Omega$ such that
\begin{equation}\label{eq:barrier-fiber-cover}
Z(f)\cap\overline\Omega\subset E=\bigcup_i\ \bigcup_{a\in M_i}Z_a,
\qquad
E_{\Gamma_i}\subset E\quad\text{for every }i,
\end{equation}
where $\Gamma_i=\Gamma_{M_i,\lambda_i}$.
\end{lemma}

The proof of this lemma can be found in Appendix~\ref{sec:compact-fiber-proof}.

We then construct $F$ from a finite sum of the functions $F_M$ defined in
\eqref{eq:stratum-integral-definition}.
Each $F_M$ is given by an integral over a boundary manifold.
For an analogue of this integral, see Rudin's
earlier work on peak interpolation~\cite[Section~3.2, formula~(32)]{Rudin1978}.
Rudin attributes this idea to Nagel~\cite{Nagel1976}.

For $\operatorname{Re}w>0$, we use the principal power $w^{-p}=\exp(-p(\log|w|+i\arg w))$, where $-\pi/2<\arg w<\pi/2$.

\begin{propositionenglish}
\label{prop:stratum-extension}
Let $\Omega$ be as in Theorem~\ref{thm:density}.
Let $(M,\lambda)$ satisfy \eqref{eq:parameter-conditions},
with $M\subset\prod_{j\in J}\partial\Omega_j$ and $\lambda=(\lambda_j)_{j\in J}$.
Assume $M\ne\varnothing$ and set $d\coloneqq\dim_{\mathbb R}M$ and $p\coloneqq d/2+1/4$.
When $d=0$, take $t=g=1$. For every integer $\ell\ge1$, the integral
\begin{equation}\label{eq:stratum-integral-definition}
F_M(z)\coloneqq\int_M t(a)^{\ell}g(a)q_a(z)^{-p}\,d\mathcal H^d(a)
\end{equation}
converges absolutely for $z\in\Omega$. The function $F_M$ is holomorphic on $\Omega$ and extends holomorphically to a neighborhood of every point of $\overline\Omega\setminus E_\Gamma$. For every $\alpha\in\mathbb N^{2n}$, there exist constants $C_\alpha,N_\alpha>0$ such that
\begin{equation}\label{eq:stratum-derivative-bound}
|D^\alpha F_M(z)|\le C_\alpha\operatorname{dist}(z,E_\Gamma)^{-N_\alpha},
\qquad z\in\overline\Omega\setminus E_\Gamma.
\end{equation}
\end{propositionenglish}
\begin{proof}
Fix an integer $\ell\ge1$.
We first prove that the integral in \eqref{eq:stratum-integral-definition}
converges absolutely for $z\in\Omega$.
For $d>0$, \eqref{eq:uniform-local-control} and $b_a(0)=g(a)$ give
$|g(a)|\le t(a)^{-1}$. For $d=0$, the same bound holds since $t=g=1$.
Define the complex measure $\sigma$ on $M$ by
\begin{equation}\label{eq:layer-finite-measure}
d\sigma(a)\coloneqq t(a)^\ell g(a)\,d\mathcal H^d(a).
\end{equation}
Since $0<t(a)\le1$, we have $t(a)^\ell|g(a)|\le t(a)^{\ell-1}\le1$.
Thus $\|\sigma\|\le\mathcal H^d(M)<\infty$ by
Corollary~\ref{thm:definable-volume}.

By \eqref{eq:parameter-conditions} and
Proposition~\ref{prop:definable-calculus}(1), both $\Gamma$
defined in \eqref{eq:parameter-weight-graph} and its closure
$\overline\Gamma$ are globally subanalytic.
Since each $\Omega_j$ is bounded and has real-analytic boundary,
$\overline\Omega$ is also globally subanalytic.
On $\overline\Omega$, define
\begin{equation}\label{eq:layer-minimum-kernel-distance}
m_\Gamma(z)\coloneqq\min_{(b,\mu)\in\overline\Gamma}
\sum_{j\in J}\mu_j|z_j-b_j|^2.
\end{equation}
By compactness of $\overline\Gamma$, the minimum is attained and
$m_\Gamma$ is continuous. By Proposition~\ref{prop:definable-calculus}(2),
$m_\Gamma$ is globally subanalytic, with zero set $E_\Gamma$ by
\eqref{eq:completed-fiber-definitions}. Thus $E_\Gamma$ is compact and
globally subanalytic. The set $E_\Gamma$ is nonempty since
$Z_a\subset E_\Gamma$ for $a\in M$.
Since $\sum_{j\in J}\mu_j=1$ for $(b,\mu)\in\overline\Gamma$,
\eqref{eq:completed-fiber-definitions} gives
$E_\Gamma\subset\partial\Omega$.

By Proposition~\ref{prop:definable-calculus}(2),
$\operatorname{dist}(\,\cdot\,,E_\Gamma)$ is globally subanalytic.
Both $m_\Gamma$ and $\operatorname{dist}(\,\cdot\,,E_\Gamma)$ have zero set
$E_\Gamma$. By Theorem~\ref{thm:compact-lojasiewicz} and
\eqref{eq:phase-lower-bound}, we obtain
\begin{equation}\label{eq:layer-uniform-spatial-lower}
\operatorname{Re}q_a(z)\ge c m_\Gamma(z)
\ge c'\operatorname{dist}(z,E_\Gamma)^\nu,
\qquad a\in M,\quad z\in\overline\Omega,
\end{equation}
Here $c,c'>0$. Since $\operatorname{diam}\overline\Omega\le1$, we can take
$\nu\ge1$ to be an integer. For $z\in\Omega$, we have
$\operatorname{dist}(z,E_\Gamma)>0$. Thus \eqref{eq:layer-finite-measure}
and \eqref{eq:layer-uniform-spatial-lower} give absolute convergence of
\eqref{eq:stratum-integral-definition} on $\Omega$.

We next show that $F_M$ extends holomorphically across
$\partial\Omega\setminus E_\Gamma$.
Choose a neighborhood $\mathcal V$ of $\overline\Omega$ with
$\mathcal V\Subset\prod_{j=1}^rU_j^q$. Since $\sum_{j\in J}\lambda_j(a)=1$,
\eqref{eq:factor-support-kernels} and \eqref{eq:phase-definition} give
\begin{equation}\label{eq:layer-spatial-derivative}
|q_a(w)|+\|d_wq_a(w)\|\le C,
\qquad a\in M,\quad w\in\mathcal V.
\end{equation}
Fix $z_0\in\overline\Omega\setminus E_\Gamma$ and set
$\delta\coloneqq\operatorname{dist}(z_0,E_\Gamma)$. Since $0<\delta\le1$,
we can choose $c_0>0$ independently of $z_0$ so that
\[
\mathcal B_{z_0}\coloneqq B(z_0,c_0\delta^\nu)\subset\mathcal V.
\]
After reducing $c_0$ if necessary, \eqref{eq:layer-uniform-spatial-lower}
and \eqref{eq:layer-spatial-derivative} give
\begin{equation}\label{eq:layer-extension-neighborhood}
\operatorname{Re}q_a(w)\ge c_1\delta^\nu,
\qquad a\in M,\quad w\in\mathcal B_{z_0},
\end{equation}
where $c_1>0$ is independent of $z_0$.

Since $\sigma$ has finite total variation, \eqref{eq:layer-extension-neighborhood}
implies that \eqref{eq:stratum-integral-definition} defines a holomorphic
function on $\mathcal B_{z_0}$. The integral agrees
with $F_M$ on $\mathcal B_{z_0}\cap\Omega$. Thus $F_M$ is holomorphic on
$\Omega$ and extends to $\mathcal B_{z_0}$, with
\begin{equation}\label{eq:layer-extension-bound}
|F_M(w)|\le C\|\sigma\|\delta^{-\nu p},
\qquad w\in\mathcal B_{z_0}.
\end{equation}

It remains to prove \eqref{eq:stratum-derivative-bound}.
By Cauchy's estimates on $\mathcal B_{z_0}$, \eqref{eq:layer-extension-bound}
gives \eqref{eq:stratum-derivative-bound} with $N_\alpha=\nu(p+|\alpha|)$.
\end{proof}

We use the following integral identity for the estimates in
Proposition~\ref{prop:stratum-barrier}.
Since the proof is elementary, we omit it.
\begin{lemma}
\label{lem:quadratic-integral}
Let $d\ge1$ be an integer, and set $p\coloneqq d/2+1/4$. Let $H$ be a $d\times d$ complex symmetric matrix with $\operatorname{Re}H>0$. For $q\in\mathbb C$ with $\operatorname{Re}q>0$ and $\xi\in\mathbb R^d$, set
\begin{equation}\label{eq:quadratic-effective-Q}
Q\coloneqq q+\frac12\xi^TH^{-1}\xi.
\end{equation}
Then $\operatorname{Re}Q>0$, and
\begin{equation}\label{eq:quadratic-integral}
\int_{\mathbb R^d}
\left(
q-i\xi\cdot u+\frac12u^THu
\right)^{-p}\,du
=
c_d\Delta(H)^{-1}Q^{-1/4},
\end{equation}
where $c_d\coloneqq(2\pi)^{d/2}\frac{\Gamma(1/4)}{\Gamma(p)}$.
Here $\Gamma(\cdot)$ is Euler's gamma function.
\end{lemma}

\begin{propositionenglish}
\label{prop:stratum-barrier}
Let $\Omega$ be as in Theorem~\ref{thm:density}.
Let $(M,\lambda)$ satisfy \eqref{eq:parameter-conditions},
with $M\subset\prod_{j\in J}\partial\Omega_j$ and $\lambda=(\lambda_j)_{j\in J}$.
Assume $M\ne\varnothing$ and take $d$, $p$, and $F_M$ as in
Proposition~\ref{prop:stratum-extension}.
For $d>0$, choose an integer $\ell>11p+1$. For $d=0$, take $\ell=1$.
There are constants $c,C>0$ and a globally subanalytic function $h_M:\Omega\to[0,\infty)$ such that
\begin{equation}\label{eq:stratum-global-lower-bound}
\operatorname{Re}F_M(z)\ge c h_M(z)-C,
\qquad z\in\Omega.
\end{equation}
For every $\zeta\in\bigcup_{a\in M}Z_a$, we also have
\begin{equation}\label{eq:stratum-fiber-divergence}
h_M(z)\longrightarrow+\infty
\qquad z\to\zeta,\quad z\in\Omega.
\end{equation}
\end{propositionenglish}

\begin{proof}
First suppose that $d=0$. Then $M$ is finite and $F_M=\sum_{a\in M}q_a^{-1/4}$.
Since $\operatorname{Re}q_a(z)>0$, we have
$\operatorname{Re}(q_a(z)^{-1/4})\ge\cos(\pi/8)|q_a(z)|^{-1/4}$.
Thus \eqref{eq:stratum-global-lower-bound} holds with the globally subanalytic
function $h_M(z)\coloneqq\sum_{a\in M}|q_a(z)|^{-1/4}$.
For $a\in M$ and $\zeta\in Z_a$, we have $q_a(z)\to0$ as $z\to\zeta$
within $\Omega$, by \eqref{eq:phase-diagonal} and \eqref{eq:completion-fiber-definition}.
Since $h_M(z)\ge |q_a(z)|^{-1/4}$, \eqref{eq:stratum-fiber-divergence} follows.

Now suppose that $d>0$. For $z\in\Omega$, set
\[
e=e(z)\coloneqq t(z_J)\in(0,1],\qquad
m\coloneqq\ell-p-1>10p,\qquad r_a\coloneqq|a-z_J|.
\]
The constants $c,C>0$ below may change from line to line.
Let $K_z\coloneqq\{a\in\overline M:t(a)\ge e/2\}$, a compact subset of $M$.
If $K_z\ne\varnothing$, let $R(z)>0$ be the minimum of
$\operatorname{Re}q_a(z)$ over $a\in K_z$.
For $\kappa\in(0,1]$ to be fixed below, set
\begin{equation}\label{eq:layer-near-condition}
\mathcal N\coloneqq\{z\in\Omega:K_z\ne\varnothing,\ R(z)<\kappa e^5\}.
\end{equation}

By \eqref{eq:phase-lower-bound} and
Lemma~\ref{lem:uniform-estimates}\ref{item:uniform-hessian-control}, there is
a constant $c_*>0$ such that
\begin{equation}\label{eq:layer-coarse-kernel}
\operatorname{Re}q_a(z)\ge c_*t(a)r_a^2,
\qquad a\in M,\quad z\in\Omega.
\end{equation}
We claim that for $s>0$ and $z\in\Omega$,
\begin{equation}\label{eq:layer-coarse-tail}
T(s,z)\coloneqq
\int_{\{a\in M:r_a\ge s\}}t(a)^\ell|g(a)||q_a(z)|^{-p}\,d\mathcal H^d(a)
\le C(1+e^m s^{-1/2}),
\end{equation}
where $C$ is independent of $s$ and $z$.
By \eqref{eq:uniform-local-control}, $|g(a)|\le t(a)^{-1}$.
Since $t(a)\le e+r_a$, \eqref{eq:layer-coarse-kernel} gives
\[
t(a)^\ell|g(a)||q_a(z)|^{-p}
\le Ct(a)^m r_a^{-2p}\le C(e^m r_a^{-2p}+r_a^{m-2p}).
\]
Since $m>2p$ and $r_a$ is bounded uniformly in $a$ and $z$, the integral
of $r_a^{m-2p}$ over $M$ is at most $C\mathcal H^d(M)<\infty$.
A dyadic sum using \eqref{eq:tools-volume-bound} gives
$\int_{r_a\ge s}r_a^{-2p}\,d\mathcal H^d(a)\le Cs^{-1/2}$,
since $d-2p=-1/2$. This proves \eqref{eq:layer-coarse-tail}.

For $z\in\Omega\setminus\mathcal N$, split \eqref{eq:stratum-integral-definition}
at $r_a=e/2$. By \eqref{eq:layer-coarse-tail}, the integral over
$\{a\in M:r_a\ge e/2\}$ has absolute value at most $T(e/2,z)\le C$.
If $r_a<e/2$, then $e/2<t(a)<3e/2$, so $a\in K_z$ and
$|q_a(z)|\ge R(z)\ge\kappa e^5$.
Since $|g(a)|\le t(a)^{-1}$ and $\ell-1>5p$, the integral over
$\{a\in M:r_a<e/2\}$ has absolute value at most
$Ce^{\ell-1}(\kappa e^5)^{-p}\le C\kappa^{-p}$.
Thus
\begin{equation}\label{eq:layer-far-bound}
|F_M(z)|\le C_\kappa,\qquad z\in\Omega\setminus\mathcal N.
\end{equation}

We next estimate $F_M$ on $\mathcal N$ using a quadratic approximation.
Set $\rho\coloneqq e^2/64$ and fix $\kappa$ so that $\sqrt{2\kappa/c_*}\le1/128$.
The functions $t$ and $(a,z)\mapsto q_a(z)$ are globally subanalytic.
By Proposition~\ref{prop:definable-calculus}, so are $R$ and $\mathcal N$.
By Proposition~\ref{thm:definable-choice}, choose a globally
subanalytic map $x:\mathcal N\to M$ such that
\[
x(z)\in K_z,\qquad \operatorname{Re}q_{x(z)}(z)=R(z).
\]
For $z\in\mathcal N$, write $x=x(z)$, $q=q_x(z)$, and $R=R(z)$.
Since $t(x)\ge e/2$, \eqref{eq:layer-coarse-kernel}
and the Lipschitz bound for $t$ give
\begin{equation}\label{eq:layer-minimum-estimates}
|x-z_J|\le \sqrt{2R/(c_*e)}\le \rho/2,
\qquad 3e/4\le t(x)\le 5e/4.
\end{equation}

Use orthonormal coordinates on $T_xM$ and set $a(u)\coloneqq\psi_x(u)$ for $|u|<\rho$.
Since $t(x)>e/2$, the function $u\mapsto\operatorname{Re}q_{a(u)}(z)$ has a local
minimum at $0$. Thus the differential of $u\mapsto q_{a(u)}(z)$ at $0$
has the form $-i\xi^T$ for some $\xi=\xi(z)\in\mathbb R^d$.
Set $H\coloneqq\mathsf H_x(z_J)$.
Since $|z_J-x|<8t(x)$, \eqref{eq:uniform-hessian-control} gives
$\operatorname{Re}H\ge t(x)I$. By Taylor's formula and \eqref{eq:uniform-local-control},
\[
\begin{gathered}
q_{a(u)}(z)=P(u)+\mathcal E(u),\qquad
P(u)\coloneqq q-i\xi\cdot u+\tfrac12u^THu,\\
|\mathcal E(u)|\le e^{-1}|u|^3,\quad |u|<\rho.
\end{gathered}
\]
Set $S(u)\coloneqq R+\tfrac14e|u|^2$. Then $\operatorname{Re}P(u)\ge S(u)$
on $\mathbb R^d$, and $|\mathcal E(u)|\le 4e^{-2}|u|S(u)\le S(u)/2$ for $|u|<\rho$.
The segment from $P(u)$ to $q_{a(u)}(z)$ therefore lies in
$\{\operatorname{Re}w\ge S(u)/2\}$.
Integrating the derivative of $w^{-p}$ along this segment gives
\[
|q_{a(u)}(z)^{-p}-P(u)^{-p}|\le Ce^{-2}|u|S(u)^{-p}.
\]

Set $\mathcal U_x\coloneqq\{a(u):|u|<\rho\}$ and use
\eqref{eq:uniform-surface-jacobian} to change variables on $\mathcal U_x$
in \eqref{eq:stratum-integral-definition}.
Set $A(u)\coloneqq t(a(u))^\ell b_x(u)$ and $A_0\coloneqq t(x)^\ell g(x)$.
By Lemma~\ref{lem:uniform-estimates}\ref{item:uniform-graph-control},
$|a(u)-x|\le2|u|$. Using \eqref{eq:uniform-local-control} and the Lipschitz
bound for $t$, we get $|A_0|\le Ce^{\ell-1}$ and
$|A(u)-A_0|\le Ce^{\ell-2}|u|$.
Combine the bounds for $A_0$, $A(u)-A_0$, and $q_{a(u)}(z)^{-p}-P(u)^{-p}$.
Since $S(u)\ge e|u|^2/4$, integration in polar coordinates gives
\begin{align*}
\int_{|u|<\rho}|A(u)q_{a(u)}(z)^{-p}-A_0P(u)^{-p}|\,du
&\le Ce^{\ell-3}\int_{|u|<\rho}|u|S(u)^{-p}\,du\\
&\le Ce^{m-2}\int_0^\rho r^{-1/2}\,dr
\le Ce^{m-1}\le C.
\end{align*}

For $y=\psi_x(u)$, we have $u=P_x(y-x)$, so \eqref{eq:uniform-graph-cover} gives
$M\cap B(x,\rho)\subset\mathcal U_x$. Since $|x-z_J|\le\rho/2$, we have
$r_a\ge\rho/2$ for $a\in M\setminus\mathcal U_x$. By \eqref{eq:layer-coarse-tail},
the integral over $M\setminus\mathcal U_x$ has absolute value at most $T(\rho/2,z)\le C$.
Since $\operatorname{Re}P(u)\ge S(u)$, we also have
$|A_0|\int_{|u|\ge\rho}|P(u)|^{-p}\,du\le Ce^m\rho^{-1/2}\le C$.
The bounds for the local error, the integral over $M\setminus\mathcal U_x$,
and the model integral over $\{|u|\ge\rho\}$ give
\begin{equation}\label{eq:layer-combined-error}
\left|F_M(z)-A_0\int_{\mathbb R^d}P(u)^{-p}\,du\right|\le C,
\qquad z\in\mathcal N.
\end{equation}

Define $Q=Q(z)$ by \eqref{eq:quadratic-effective-Q} and set
$\gamma\coloneqq g(x)/\Delta(H)$. By Lemma~\ref{lem:quadratic-integral},
$\operatorname{Re}Q>0$, and by \eqref{eq:uniform-hessian-control},
$|\gamma-1|\le1/4$. Thus
\[
\operatorname{Re}(\gamma Q^{-1/4})
\ge \bigl(\cos(\pi/8)-1/4\bigr)|Q|^{-1/4}.
\]
By \eqref{eq:quadratic-integral} and \eqref{eq:layer-combined-error},
\begin{equation}\label{eq:layer-quadratic-model-value}
\operatorname{Re}F_M(z)\ge c\,t(x(z))^\ell|Q(z)|^{-1/4}-C,
\qquad z\in\mathcal N.
\end{equation}
Set
\begin{equation}\label{eq:layer-subanalytic-model}
h_M(z)\coloneqq
\begin{cases}
t(x(z))^\ell|Q(z)|^{-1/4},&z\in\mathcal N,\\
0,&z\in\Omega\setminus\mathcal N.
\end{cases}
\end{equation}
Then \eqref{eq:layer-far-bound} and \eqref{eq:layer-quadratic-model-value}
give \eqref{eq:stratum-global-lower-bound}.
In local globally subanalytic orthonormal frames, $q$, $\xi$,
and $H$ are globally subanalytic by Lemma~\ref{lem:uniform-estimates} and
Proposition~\ref{prop:definable-calculus}. Since $\xi^TH^{-1}\xi$ is invariant
under orthogonal changes of frame, $Q$ is globally subanalytic on $\mathcal N$.
Thus $h_M$ is nonnegative and globally subanalytic on $\Omega$.

It remains to prove \eqref{eq:stratum-fiber-divergence}.
Fix $a\in M$ and $\zeta\in Z_a$.
As $z\to\zeta$ within $\Omega$,
\eqref{eq:completion-fiber-definition} gives $z_J\to a$.
By continuity,
\[
e(z)\to t(a)>0,\qquad q_a(z)\to q_a(a)=0.
\]
Thus $a\in K_z$ for $z$ near $\zeta$, and
$0<R(z)\le\operatorname{Re}q_a(z)\to0$.
It follows that $z\in\mathcal N$ near $\zeta$.
By \eqref{eq:layer-minimum-estimates}, $x(z)\to a$.

The function $q_b(w)$ and its differential in $b$
are continuous in $(b,w)$.
Since $x(z)\to a$ and $z_J\to a$,
\eqref{eq:phase-diagonal} gives
\[
q(z)\to0,\qquad |\xi(z)|\to0.
\]
Here $|\xi(z)|$ is the norm of the differential of
$b\mapsto q_b(z)$ at $b=x(z)$.
By \eqref{eq:uniform-hessian-control} and
\eqref{eq:quadratic-effective-Q},
\[
|Q(z)|\le |q(z)|+\frac{|\xi(z)|^2}{2t(x(z))}\longrightarrow0.
\]
Since $t(x(z))\to t(a)>0$, \eqref{eq:layer-subanalytic-model} gives
\eqref{eq:stratum-fiber-divergence}.
\end{proof}

\begin{proof}[Proof of Lemma~\ref{thm:barrier}]

Let $E$ and the pairs $(M_i,\lambda_i)$ be as in Lemma~\ref{lem:compact-fibers}.
We may assume that each $M_i$ is nonempty. Write $\Gamma_i=\Gamma_{M_i,\lambda_i}$.
For each $i$, choose $\ell_i$, $F_i=F_{M_i}$, and $h_i=h_{M_i}$
as in Proposition~\ref{prop:stratum-barrier}.
Set $\Psi=1+\sum_i h_i$.
By \eqref{eq:stratum-global-lower-bound}, there are $c_*,C_*>0$ such that
\begin{equation}\label{eq:barrier-function}
F\coloneqq C_*+\sum_i F_i,
\qquad\operatorname{Re}F\ge c_*\Psi\quad\text{on }\Omega.
\end{equation}
By \eqref{eq:stratum-fiber-divergence} and \eqref{eq:barrier-fiber-cover},
for every $\zeta\in E$ we have
\begin{equation}\label{eq:barrier-psi-divergence}
\Psi(z)\to+\infty\qquad\text{as }z\to\zeta\text{ within }\Omega.
\end{equation}

Set $K_v\coloneqq\overline{\{(z,\Psi(z)^{-1}):z\in\Omega\}}$.
Since $\Psi\ge1$, $K_v$ is a closed subset of the compact set
$\overline\Omega\times[0,1]$ and hence compact.
The graph of $\Psi^{-1}$ is globally subanalytic since each $h_i$ is globally
subanalytic. 
By Proposition~\ref{prop:definable-calculus}(1), $K_v$ is globally subanalytic
as the closure of the graph of $\Psi^{-1}$.
If $(\zeta,s)\in K_v$ and $\zeta\in E$, then $s=0$ by
\eqref{eq:barrier-psi-divergence}.
Apply Theorem~\ref{thm:compact-lojasiewicz} on $K_v$ to the continuous
functions $(z,s)\mapsto\operatorname{dist}(z,E)$ and $(z,s)\mapsto s$.
It gives $\operatorname{dist}(z,E)\ge c_0s^r$ on $K_v$, and hence
\[
\operatorname{Re}F(z)\ge c_*\Psi(z)
\ge c_*c_0^{1/r}\operatorname{dist}(z,E)^{-1/r},
\qquad z\in\Omega.
\]
The compact graph is used here because the functions $h_i$ need not
be continuous.

By Proposition~\ref{prop:stratum-extension} and $E_{\Gamma_i}\subset E$,
$F$ extends holomorphically across $\partial\Omega\setminus E$.
By \eqref{eq:stratum-global-lower-bound} and Theorem~\ref{thm:compact-lojasiewicz},
\eqref{eq:barrier-growth} holds on $\Omega$. By continuity of $F$ and
$\operatorname{dist}(\cdot,E)$, \eqref{eq:barrier-growth} extends to
$\overline\Omega\setminus E$.
Since $\operatorname{dist}(z,E_{\Gamma_i})\ge\operatorname{dist}(z,E)$,
\eqref{eq:stratum-derivative-bound} and \eqref{eq:barrier-function}
give \eqref{eq:barrier-derivatives}.
\end{proof}

\appendix
\refstepcounter{section}
\section*{Appendix. Subanalytic geometry and geometric constructions}\label{sec:geometric-appendix}

\subsection{Preliminaries on subanalytic geometry}\label{sec:subanalytic-tools}

We recall some definitions and results from subanalytic geometry
used in this paper.
A set $M\subset\mathbb R^d$ is locally closed if $M=O\cap\overline M$ for some open set $O\subset\mathbb R^d$.

A set $A\subset\mathbb R^d$ is semianalytic if every $a\in\mathbb R^d$ has an open neighborhood $U$ such that
\[
A\cap U=\bigcup_{i=1}^{q}\bigcap_{j=1}^{s_i}X_{ij},
\]
where each $X_{ij}$ is either $\{x\in U:f_{ij}(x)=0\}$ or $\{x\in U:f_{ij}(x)>0\}$ for some real-analytic function $f_{ij}$ on $U$.
Moreover, a set $A\subset\mathbb R^d$ is subanalytic if every $a\in\mathbb R^d$ has a neighborhood $U$ such that $A\cap U$ is the coordinate projection of a relatively compact semianalytic set
\cite{BierstoneMilman1988}.
Set $\mathcal V_d(x)\coloneqq x/\sqrt{1+|x|^2}$.
A set $A\subset\mathbb R^d$ is globally semianalytic if $\mathcal V_d(A)$ is semianalytic in $\mathbb R^d$.
A set is globally subanalytic if it is the coordinate projection of a globally semianalytic set
\cite[Definitions~1.1.3 and~1.1.6]{Valette2025}.
A map is globally subanalytic if its graph is globally
subanalytic.

\begin{propositionenglish}[{\cite[Theorem~2.1.4 and Proposition~2.1.5]{Valette2025}}]\label{prop:definable-calculus}
The following properties hold.
  \begin{enumerate}[label=(\arabic*)]
\item
Globally subanalytic sets are closed under finite unions, finite intersections, complements, Cartesian products, coordinate projections, and closure.
Sets defined from globally subanalytic sets by existential or universal quantification over real variables are also globally subanalytic.
\item
The distance to a nonempty globally subanalytic set is globally subanalytic.
Let $A\subset\mathbb R^m\times\mathbb R^n$ and $f:A\to\mathbb R$ be globally subanalytic.
Define
\[
u(t)\coloneqq\sup_{(t,x)\in A}f(t,x),
\qquad
v(t)\coloneqq\inf_{(t,x)\in A}f(t,x).
\]
Both $u$ and $v$ are globally subanalytic wherever finite.
\item
Let $M\subset\mathbb R^n$ be a globally subanalytic $C^1$ submanifold. Then its tangent bundle
\[
TM=\{(x,v)\in\mathbb R^n\times\mathbb R^n:x\in M,\ v\in T_xM\}
\]
is globally subanalytic.
If $f:U\to\mathbb R^p$ is a globally subanalytic $C^k$ map on an open set $U\subset\mathbb R^n$, then, for every multi-index $\alpha$ with $|\alpha|\le k$, the map $D ^\alpha f:U\to\mathbb R^p$ is globally subanalytic.
\end{enumerate}
\end{propositionenglish}

\begin{corollaryenglish}[{\cite[Corollary~2.11]{BierstoneMilman1988}, \cite[Theorem~1.2.3 and Remark~1.8.3]{Valette2025}}]
\label{thm:analytic-partition}
The following properties hold.
\begin{enumerate}
\item
Let $A$ be a compact semianalytic set and let $A_1,\ldots,A_p\subset A$ be semianalytic.
Then $A$ admits a finite real-analytic stratification
$A=\bigsqcup_{\alpha=1}^N S_\alpha$,
where each $S_\alpha$ is semianalytic and, for every $j=1,\ldots,p$,
$A_j=\bigsqcup_{\alpha\in I_j}S_\alpha$
for some $I_j\subset\{1,\ldots,N\}$.
\item
Let $A$ be globally subanalytic and let $h:A\to\mathbb R^m$ be a globally subanalytic map.
There is a finite partition $A=\bigsqcup_\alpha M_\alpha$ such that each $M_\alpha$ is a locally closed, globally subanalytic embedded real-analytic submanifold and each $h|_{M_\alpha}$ is real-analytic.
\end{enumerate}
\end{corollaryenglish}

\begin{propositionenglish}[{\cite[Proposition~2.2.1]{Valette2025}}]\label{thm:definable-choice}
Let $A\subset\mathbb R^m\times\mathbb R^n$ be globally subanalytic and let $\pi(x,y)\coloneqq x$.
Then there is a globally subanalytic map $f:\pi(A)\to\mathbb R^n$ such that $(x,f(x))\in A$ for every $x\in\pi(A)$.
\end{propositionenglish}

\begin{lemma}\label{lem:subanalytic-right-inverse}
Let $X\subset\mathbb R^n$ and $Y\subset\mathbb R^m$ be globally subanalytic sets, and let $p:X\to Y$ be a surjective globally subanalytic map.
Then there is a globally subanalytic map $s:Y\to X$ such that
$p\circ s=\operatorname{id}_Y$.
Equivalently, the following diagram commutes.
\[
\begin{tikzpicture}[baseline=(current bounding box.center),>=stealth]
\node (Y) at (0,0) {$Y$};
\node (X) at (3,0) {$X$};
\node (Yprime) at (3,-1.5) {$Y$};
\draw[->,dashed] (Y) -- node[above] {$\exists\, s$} (X);
\draw[->] (X) -- node[right] {$p$} (Yprime);
\draw[->] (Y) -- node[below left] {$\operatorname{id}_Y$} (Yprime);
\end{tikzpicture}
\]
\end{lemma}

\begin{proof}
The set $A\coloneqq\{(y,x)\in Y\times X:p(x)=y\}$ is globally subanalytic, and its projection onto the first factor is $Y$.
Proposition~\ref{thm:definable-choice} gives a globally subanalytic map $s:Y\to X$ with $(y,s(y))\in A$ for every $y\in Y$.
Thus $p(s(y))=y$ for every $y\in Y$.
\end{proof}

\begin{theoremenglish}[{\cite[Theorem~0.1]{BierstoneMilman1988}}]\label{thm:subanalytic-uniformization}
Let $X$ be a compact subanalytic subset of a real-analytic manifold $P$.
Then there is a compact real-analytic manifold $N$ of the same dimension as $X$ and a proper real-analytic map $\varphi:N\to P$ such that $\varphi(N)=X$.
\end{theoremenglish}

\begin{theoremenglish}[{\L{}ojasiewicz inequality, \cite[Theorem~6.4]{BierstoneMilman1988}}]\label{thm:compact-lojasiewicz}
Let $K$ be a subset of a real-analytic manifold and let $f,g:K\to\mathbb R$ be subanalytic functions with compact graphs.
If $f^{-1}(0)\subset g^{-1}(0)$, then there are constants $c,r>0$ such that
$|f(x)|\ge c|g(x)|^r$
for all $x\in K$.
\end{theoremenglish}

\begin{corollaryenglish}[{\cite[Corollary~1]{LoiPhien2014}}]\label{thm:definable-volume}
Let $A\subset\mathbb R^n$ be a globally subanalytic set of dimension $d$.
Then there is a constant $C_A>0$, depending only on $A$, such that
\begin{equation}\label{eq:tools-volume-bound}
\mathcal H^d(A\cap B(y,r))\le C_A r^d
\end{equation}
for all $y\in\mathbb R^n$ and $r>0$.
In particular, $\mathcal H^d(A)<\infty$ whenever $A$ is bounded.
\end{corollaryenglish}

\subsection{Geometric constructions}\label{sec:contact-cover}

We use the defining functions $\rho_j$ chosen in Section~\ref{sec:preliminary-estimates}.
We establish the geometric facts needed for the construction in Lemma~\ref{thm:barrier}.

\begin{lemma}\label{lem:contact}
Let $\Omega$ and $f=(f_1,\ldots,f_m)$ be as in Theorem~\ref{thm:density}.
Suppose that $Z(f)\cap\Omega=\varnothing$ and
$Z(f)\cap\overline\Omega\ne\varnothing$.
Then there exist finitely many nonempty sets $J_\ell\subset\{1,\ldots,r\}$ and bounded, locally closed, globally subanalytic embedded real-analytic manifolds
$M_\ell\subset\prod_{j\in J_\ell}\partial\Omega_j$
with positive, real-analytic, globally subanalytic weights
$\lambda_{\ell,j}:M_\ell\to(0,1]$, $j\in J_\ell$, such that,
for every $\ell$, every $a\in M_\ell$, and every $v\in T_aM_\ell$,
\begingroup
\begin{equation}\label{eq:contact-weight-identities}
\sum_{j\in J_\ell}\lambda_{\ell,j}(a)=1,
\qquad
\sum_{j\in J_\ell}
\lambda_{\ell,j}(a)\partial\rho_j(a_j)[v_j]=0.
\end{equation}
\endgroup
Moreover,
\begin{equation}\label{eq:contact-fiber-cover}
Z(f)\cap\overline\Omega\subset\bigcup_\ell\ \bigcup_{a\in M_\ell}Z_a.
\end{equation}
\end{lemma}

\begin{proof}
Since the real and imaginary parts of $f_\nu$ and the boundary defining functions are real-analytic, $Z(f)\cap\overline\Omega$ is semianalytic. Let $K_j\coloneqq\{x\in Z(f)\cap\overline\Omega:x_j\in\partial\Omega_j\}$ for $j=1,\ldots,r$.
Each $K_j$ is also semianalytic.
By Corollary~\ref{thm:analytic-partition}(1), we choose a finite real-analytic stratification $\mathscr T$ of $Z(f)\cap\overline\Omega$ compatible with $K_1,\ldots,K_r$.

Fix a stratum $T\in\mathscr T$. Let $A\coloneqq\{j:T\subset K_j\}$. Since $T\subset Z(f)\cap\overline\Omega$ and $Z(f)\cap\Omega=\varnothing$, we have $A\ne\varnothing$.
For every $x\in T$, the compatibility of $\mathscr T$ with $K_1,\ldots,K_r$ gives
\begin{equation}\label{eq:contact-stratum-coordinates}
x_j\in\partial\Omega_j,\qquad j\in A,
\end{equation}
and
\begin{equation}\label{eq:contact-stratum-interior-coordinates}
x_j\in\Omega_j,\qquad j\notin A.
\end{equation}

For $x\in T$, define the real linear subspace
\begingroup
\[
L_x\coloneqq
\left\{
\bigl(\operatorname{Im}\bigl(\partial\rho_j(x_j)[v_j]\bigr)\bigr)_{j\in A}
:v\in T_xT
\right\}
\subset\mathbb R^A,
\]
\endgroup
where $T_xT$ is the real tangent space to $T$ at $x$.
We first show that, for any $x\in T$,
\begin{equation}\label{eq:fiber-no-positive}
L_x\cap(0,\infty)^A=\varnothing.
\end{equation}
Otherwise, there exist $x\in T$ and $v\in T_xT$ such that
\begingroup
\begin{equation}\label{eq:fiber-positive-direction}
\operatorname{Im}\bigl(\partial\rho_j(x_j)[v_j]\bigr)>0
\end{equation}
\endgroup
for all $j\in A$.
Choose a real-analytic curve
$\gamma:(-\varepsilon,\varepsilon)\longrightarrow T$
with $\gamma(0)=x$ and $\gamma'(0)=v$.
Extend $\gamma$ holomorphically to a neighborhood of $0$ in $\mathbb C$, and denote the extension by $\widehat\gamma$.
Since $\gamma(t)\in T\subset Z(f)$, we have $f_\nu(\widehat\gamma(t))=0$ for all $\nu=1,\ldots,m$ and all sufficiently small real $t$.
By the identity theorem for holomorphic functions of one variable, applied to
$f_\nu\circ\widehat\gamma$, we obtain
\begin{equation}\label{eq:fiber-complexified-zero}
f_\nu(\widehat\gamma(\zeta))=0
\end{equation}
for all $\nu=1,\ldots,m$ and all complex $\zeta$ sufficiently close to $0$.

For $j\in A$, Taylor expansion at $0$ gives
$\widehat\gamma_j(i\tau)=x_j+i\tau v_j+O(\tau^2)$.
Expanding $\rho_j$ at $x_j$ and using $\rho_j(x_j)=0$, we obtain
\begingroup
\[
\begin{aligned}
\rho_j(\widehat\gamma_j(i\tau))
&=\rho_j(x_j)+\tau\,d \rho_j(x_j)[iv_j]+O(\tau^2)\\
&=2\tau\operatorname{Re}\bigl(i\,\partial\rho_j(x_j)[v_j]\bigr)+O(\tau^2)\\
&=-2\tau\operatorname{Im}\bigl(\partial\rho_j(x_j)[v_j]\bigr)+O(\tau^2).
\end{aligned}
\]
\endgroup
For $j\in A$, \eqref{eq:fiber-positive-direction} gives
\begin{equation}\label{eq:fiber-interior-inclusion}
\widehat\gamma_j(i\tau)\in\Omega_j
\end{equation}
for all sufficiently small $\tau>0$.
For $j\notin A$, the same inclusion follows from \eqref{eq:contact-stratum-interior-coordinates} and the continuity of $\widehat\gamma_j$.
Since the number of factors $\Omega_1,\ldots,\Omega_r$ is finite, we can choose $\tau>0$ small enough that \eqref{eq:fiber-interior-inclusion} holds for every $j=1,\ldots,r$.
Combining \eqref{eq:fiber-interior-inclusion} with \eqref{eq:fiber-complexified-zero},
we obtain $\widehat\gamma(i\tau)\in Z(f)\cap\Omega$, contrary to the
assumption that $Z(f)\cap\Omega=\varnothing$.
Thus \eqref{eq:fiber-no-positive} holds.

By \eqref{eq:fiber-no-positive} and the separation theorem for convex sets,
for each $x\in T$ there exists a nonzero nonnegative vector
$\mu=(\mu_j)_{j\in A}$ such that $\sum_{j\in A}\mu_jy_j=0$
for all $y\in L_x$.
Normalize $\mu$ so that $\sum_{j\in A}\mu_j=1$.
By the definition of $L_x$, we obtain
\begingroup
\begin{equation}\label{eq:fiber-normalized-weights}
\mu_j\ge0,\qquad
\sum_{j\in A}\mu_j=1,\qquad
\sum_{j\in A}
\mu_j\operatorname{Im}\bigl(\partial\rho_j(x_j)[v_j]\bigr)=0
\end{equation}
\endgroup
for all $v\in T_xT$.

For $j\in A$, the function $x\mapsto\rho_j(x_j)$ vanishes identically on $T$. Hence
\begingroup
\begin{equation}\label{eq:fiber-real-tangent-identity}
0=d \rho_j(x_j)[v_j]
=2\operatorname{Re}\bigl(\partial\rho_j(x_j)[v_j]\bigr)
\end{equation}
\endgroup
for all $v\in T_xT$.
Combining \eqref{eq:fiber-real-tangent-identity} with \eqref{eq:fiber-normalized-weights} shows that
\begingroup
\begin{equation}\label{eq:fiber-tangent-identity}
\sum_{j\in A}
\mu_j\partial\rho_j(x_j)[v_j]=0
\end{equation}
\endgroup
for all $v\in T_xT$.

For each nonempty $J\subset A$, let $\mathcal P_J$ be the set of pairs
$(x,\mu)\in T\times[0,1]^A$ satisfying $\sum_{j\in A}\mu_j=1$ and
\begin{equation*}
\mu_j>0\quad\text{for }j\in J,\qquad
\mu_j=0\quad\text{for }j\in A\setminus J.
\end{equation*}

The bounded semianalytic set $T$ and the restrictions of $\partial\rho_j$
to the compact real-analytic boundaries $\partial\Omega_j$ are globally subanalytic.
By Proposition~\ref{prop:definable-calculus}, the tangent bundle $TT$
and the set $\mathcal P_J$ are globally subanalytic. Hence the set
\[
\mathcal B_J\coloneqq\left\{(x,\mu,v):(x,\mu)\in\mathcal P_J,\ (x,v)\in TT,\ \sum_{j\in A}\mu_j\partial\rho_j(x_j)[v_j]\ne0\right\}
\]
is globally subanalytic.

Writing $p_{12}(x,\mu,v)\coloneqq (x,\mu)$, we define
\[
\begin{aligned}
\mathcal L_J
&\coloneqq\left\{(x,\mu)\in\mathcal P_J:
\sum_{j\in A}\mu_j\partial\rho_j(x_j)[v_j]=0
\text{ for all }v\in T_xT\right\}\\
&=\mathcal P_J\setminus p_{12}(\mathcal B_J).
\end{aligned}
\]
It follows that $\mathcal L_J$ is globally subanalytic.
Also, $\mathcal L_J$ is bounded because $T$ is bounded.

We now consider those $J$ for which $\mathcal L_J\ne\varnothing$.
Let $\pi_J$ be the projection
\[
\pi_J:\mathcal L_J\longrightarrow
\prod_{j\in J}\partial\Omega_j,
\qquad
\pi_J(x,\mu)\coloneqq x_J,
\]
where $x_J\coloneqq(x_j)_{j\in J}$. Let $Y_J\coloneqq\pi_J(\mathcal L_J)$.

Applying Lemma~\ref{lem:subanalytic-right-inverse} with $p=\pi_J:\mathcal L_J\to Y_J$, we obtain a globally subanalytic map
\begin{equation}\label{eq:fiber-selection}
s:Y_J\longrightarrow\mathcal L_J,
\qquad
s(a)=\bigl(X(a),\Lambda(a)\bigr),
\qquad
X(a)_J=a.
\end{equation}
The following diagram commutes.
\begin{equation*}
\begin{tikzpicture}[baseline=(current bounding box.center),>=stealth]
\node (A) at (0,0) {$Y_J$};
\node (B) at (4,0) {$\mathcal L_J$};
\node (C) at (4,-1.5) {$Y_J$};
\draw[->,dashed] (A) -- node[above] {$\exists\, s$} (B);
\draw[->] (B) -- node[right] {$\pi_J$} (C);
\draw[->] (A) -- node[below left] {$\operatorname{id}_{Y_J}$} (C);
\end{tikzpicture}
\end{equation*}

Applying Corollary~\ref{thm:analytic-partition}(2) to $s$, we obtain a finite partition
\begin{equation}\label{eq:fiber-analytic-partition}
Y_J=\bigsqcup_\ell M_\ell,
\end{equation}
where each $M_\ell$ is a locally closed, globally subanalytic embedded real-analytic manifold and $s|_{M_\ell}$ is real-analytic.

Set
\begingroup
\begin{equation}\label{eq:fiber-selected-functions}
x_\ell\coloneqq X|_{M_\ell},
\qquad
\mu_\ell\coloneqq \Lambda|_{M_\ell},
\qquad
\lambda_\ell\coloneqq P_J\circ\mu_\ell,
\end{equation}
where $P_J:\mathbb R^A\to\mathbb R^J$, $(\mu_j)_{j\in A}\mapsto(\mu_j)_{j\in J}$.
\endgroup

By \eqref{eq:fiber-selection} and \eqref{eq:fiber-selected-functions}, we obtain
\begin{equation}\label{eq:fiber-selected-data}
\bigl(x_\ell(a),\mu_\ell(a)\bigr)\in\mathcal L_J,
\qquad
(x_\ell(a))_J=a
\end{equation}
for all $a\in M_\ell$.
By \eqref{eq:fiber-selected-data} and the definition of $\mathcal L_J$,
the weights $\lambda_{\ell,j}$ are positive and satisfy the first identity
in \eqref{eq:contact-weight-identities}, with $J_\ell=J$.
The construction of $M_\ell$ and \eqref{eq:fiber-selected-functions} also show that $x_\ell$, $\mu_\ell$, and $\lambda_{\ell,j}$ are real-analytic and globally subanalytic.

It remains to prove the second identity in
\eqref{eq:contact-weight-identities}.
Fix $a\in M_\ell$ and $v\in T_aM_\ell$, and let $w\coloneqq d x_\ell(a)[v]$.
Since $x_\ell:M_\ell\to T$, we have $w\in T_{x_\ell(a)}T$.
Differentiating the identity in \eqref{eq:fiber-selected-data}, we obtain $w_j=v_j$ for all $j\in J$.

Apply \eqref{eq:fiber-tangent-identity} at $x_\ell(a)$ with the weights $\mu_\ell(a)$ and the tangent vector $w$.
Using \eqref{eq:fiber-selected-functions}, \eqref{eq:fiber-selected-data}, and the fact that $\mu_{\ell,j}(a)=0$ for $j\in A\setminus J$, we obtain
\begingroup
\[
\begin{aligned}
\sum_{j\in J}
\lambda_{\ell,j}(a)\partial\rho_j(a_j)[v_j]
=\sum_{j\in A}
\mu_{\ell,j}(a)
\partial\rho_j(x_{\ell,j}(a))[w_j]
=0.
\end{aligned}
\]
\endgroup
This proves \eqref{eq:contact-weight-identities}.

For each $T\in\mathscr T$ and each nonempty $J\subset A$ with $\mathcal L_J\ne\varnothing$,
take the manifolds in \eqref{eq:fiber-analytic-partition} and the weights in \eqref{eq:fiber-selected-functions}.
This gives finitely many pairs, which we denote by $(M_\ell,\lambda_\ell)$, with $M_\ell\subset\prod_{j\in J_\ell}\partial\Omega_j$.

We now prove \eqref{eq:contact-fiber-cover}.
For each $x\in Z(f)\cap\overline\Omega$, there is a stratum $T\in\mathscr T$ such that $x\in T$.
Choose a vector $\mu$ satisfying \eqref{eq:fiber-normalized-weights} and \eqref{eq:fiber-tangent-identity}, and let $J\coloneqq\{j\in A:\mu_j>0\}$. The normalization in \eqref{eq:fiber-normalized-weights} gives $J\ne\varnothing$.
By the definitions of $\mathcal L_J$ and $Y_J$,
$(x,\mu)\in\mathcal L_J$ and $a\coloneqq x_J\in Y_J$.
By \eqref{eq:fiber-analytic-partition}, $a\in M_\ell$ for some $\ell$ with $J_\ell=J$.
Since $x\in\overline\Omega$ and $x_J=a$, \eqref{eq:completion-fiber-definition} gives $x\in Z_a$.
This proves \eqref{eq:contact-fiber-cover}.
\end{proof}

\subsection{Proof of Lemma~\ref{lem:compact-fibers}}\label{sec:compact-fiber-proof}

Lemma~\ref{lem:contact} provides finitely many manifolds $M_i$
with weights $\lambda_i$ satisfying \eqref{eq:contact-fiber-cover}.
In Section~\ref{sec:barrier-proof}, we use these manifolds and weights
to construct the functions $F_M$ by \eqref{eq:stratum-integral-definition}.
For each pair $(M,\lambda)$, however, the estimates
\eqref{eq:stratum-derivative-bound}, \eqref{eq:stratum-global-lower-bound},
and \eqref{eq:stratum-fiber-divergence}
do not control the behavior of $F_M$ on
\[
E_\Gamma\setminus\bigcup_{a\in M}Z_a.
\]
We therefore need a further geometric construction to address this issue.
This is provided by Lemma~\ref{lem:compact-fibers}.

\begin{proof}
Fix one of the pairs $(M,\lambda)$ given by Lemma~\ref{lem:contact}, and write
$\Gamma=\Gamma_{M,\lambda}$. We will construct finitely many pairs
$(M_i,\lambda_i)$ satisfying \eqref{eq:parameter-conditions}, with
$M_i\ne\varnothing$, such that
\begin{equation}\label{eq:compact-fiber-cover}
E_\Gamma=\bigcup_i\ \bigcup_{a\in M_i} Z_a,
\qquad
E_{\Gamma_{M_i,\lambda_i}}\subset E_\Gamma\quad\text{for every }i.
\end{equation}

Write
\begin{equation}\label{eq:completion-simplex}
\Delta_J\coloneqq \left\{\mu=(\mu_j)_{j\in J}\in\mathbb R^J:
\mu_j\ge0,\ \sum_{j\in J}\mu_j=1\right\},
\qquad
P\coloneqq \prod_{j\in J}\partial\Omega_j\times\mathbb R^J.
\end{equation}
By \eqref{eq:parameter-weights} and \eqref{eq:parameter-weight-graph}, we have
$\Gamma\subset\prod_{j\in J}\partial\Omega_j\times\Delta_J$.
The product on the right-hand side is compact and globally subanalytic,
and $\Gamma$ is globally subanalytic, so $\overline\Gamma$ is compact and globally subanalytic.

Now define
\begin{equation}\label{eq:completion-incidence}
\mathcal A\coloneqq \left\{(z,b,\mu)\in\overline\Omega\times\overline\Gamma:
\sum_{j\in J}\mu_j|z_j-b_j|^2=0\right\}.
\end{equation}
The defining function in \eqref{eq:completion-incidence} is continuous and globally subanalytic,
so $\mathcal A$ is compact and globally subanalytic.
Since $E_\Gamma$ is the projection of $\mathcal A$ onto the $z$ coordinates,
$E_\Gamma$ is also compact and globally subanalytic by Proposition~\ref{prop:definable-calculus}(1).

For $(b,\mu)\in\overline\Gamma$, it is easy to see from \eqref{eq:completed-fiber-definitions} that
\begin{equation}\label{eq:completion-support-fiber}
Z_{b,\mu}
=\{z\in\overline\Omega:z_j=b_j\text{ for all }j\text{ with }\mu_j>0\}.
\end{equation}
Since $\mu\in\Delta_J$, \eqref{eq:completion-support-fiber}
gives $E_\Gamma\subset\partial\Omega$.
For $a\in M$, all the weights are positive, so
\eqref{eq:completion-support-fiber} and \eqref{eq:completion-fiber-definition}
give $Z_{a,\lambda(a)}=Z_a$.
Since $(a,\lambda(a))\in\overline\Gamma$, we have
\begin{equation}\label{eq:original-fibers-in-completion}
\bigcup_{a\in M}Z_a\subset E_\Gamma.
\end{equation}

Since $M$ is locally closed, there is an open set
$O\subset\prod_{j\in J}\mathbb C^{n_j}$ such that
$M=O\cap\overline M$.
It is easy to see from this identity and the continuity of $\lambda$ that
$\Gamma=\overline\Gamma\cap(O\times\mathbb R^J)$.

Since $\overline\Gamma$ is a closed subanalytic subset of the manifold $P$
defined in \eqref{eq:completion-simplex}, Theorem~\ref{thm:subanalytic-uniformization}
gives a real-analytic manifold $N$ and a proper real-analytic map
\begin{equation}\label{eq:completion-uniformization}
\pi:N\longrightarrow P,
\qquad \pi(N)=\overline\Gamma.
\end{equation}
The manifold $N$ is compact because $\pi$ is proper and $\overline\Gamma$ is compact.

The connected components of $N$ are open and closed because $N$ is locally connected,
and there are only finitely many of them because $N$ is compact.
Denote them by $C_1,\ldots,C_s$, and set
\begin{equation}\label{eq:completion-selected-components}
N_0\coloneqq \bigcup_{\{k:C_k\cap\pi^{-1}(\Gamma)\ne\varnothing\}}C_k,
\qquad
U_0\coloneqq N_0\cap\pi^{-1}(\Gamma).
\end{equation}
Then $N_0$ is compact, and $U_0$ meets every connected component of $N_0$.
Since $\Gamma=\overline\Gamma\cap(O\times\mathbb R^J)$, $U_0$ is also open in $N_0$.

Moreover, \eqref{eq:completion-uniformization} and
\eqref{eq:completion-selected-components} give $\Gamma\subset\pi(N_0)$.
Since $N_0$ is compact, $\pi(N_0)$ is closed in $P$.
Together with $\Gamma\subset\pi(N_0)\subset\overline\Gamma$, this yields
$\pi(N_0)=\overline\Gamma$.
The following diagram commutes.
\begin{equation*}
\begin{tikzpicture}[baseline=(current bounding box.center),>=stealth]
\node (U) at (0,0) {$U_0$};
\node (M) at (3,0) {$N_0$};
\node (N) at (6,0) {$N$};
\node (G) at (0,-2.0) {$\Gamma$};
\node (H) at (3,-2.0) {$\overline\Gamma$};
\node (K) at (6,-2.0) {$\overline\Gamma$};
\node (P) at (8.5,-2.0) {$P$};
\draw[right hook->] (U) -- (M);
\draw[right hook->] (M) -- (N);
\draw[right hook->] (G) -- (H);
\draw[->] (H) -- node[above] {$\operatorname{id}_{\overline\Gamma}$} (K);
\draw[right hook->] (K) -- (P);
\draw[->>] (U) -- node[right] {$\pi|_{U_0}$} (G);
\draw[->>] (M) -- node[right] {$\pi|_{N_0}$} (H);
\draw[->>] (N) -- node[right] {$\pi$} (K);
\end{tikzpicture}
\end{equation*}

Define a complex-valued real-analytic $1$-form $\alpha$ on $P$ by
\[
\alpha\bigl((b,\mu),(v,\eta)\bigr)
\coloneqq \sum_{j\in J}\mu_j\partial\rho_j(b_j)[v_j],
\]
where $(b,\mu)\in P$ and $(v,\eta)\in T_{(b,\mu)}P$.
By \eqref{eq:parameter-weights}, we have
$\alpha(x,v)=0$ for $x\in\Gamma$ and $v\in T_x\Gamma$.
Thus $\alpha|_{T\Gamma}=0$.

We consider the pullback $\pi^*\alpha$, given by
\[
(\pi^*\alpha)(u,\zeta)
=\alpha\bigl(\pi(u),d \pi(u)[\zeta]\bigr),
\qquad u\in N_0,\ \zeta\in T_uN_0.
\]
Since $U_0$ is open in $N_0$ and $\pi(U_0)=\Gamma$,
the identity $\alpha|_{T\Gamma}=0$ implies that $\pi^*\alpha$ vanishes on $U_0$.
Since $\alpha$ and $\pi$ are real-analytic, so is $\pi^*\alpha$.
Since $U_0$ meets every connected component of $N_0$, the identity theorem for real-analytic functions gives
$\pi^*\alpha=0$ on $N_0$.

Since $N_0$ is compact, we can choose finitely many real-analytic coordinate para\-metri\-za\-tions
\[
\chi_\ell:V_\ell\longrightarrow N_0,\qquad \ell=1,\ldots,q,
\]
such that $N_0=\bigcup_{\ell=1}^q\chi_\ell(V_\ell)$. Here each $V_\ell\subset\mathbb R^d$ is a bounded open box, with $d\coloneqq\dim N_0$,
and each $\chi_\ell$ extends real-analytically to a neighborhood of $\overline V_\ell$.

For $u\in V_\ell$, set
\begin{equation}\label{eq:completion-coordinate-maps}
(b^\ell(u),\mu^\ell(u))\coloneqq\pi(\chi_\ell(u)).
\end{equation}
These maps extend real-analytically to neighborhoods of the closed boxes
and are therefore globally subanalytic on $V_\ell$.

For each nonempty $I\subset J$, let $P_I((x_j)_{j\in J})\coloneqq (x_j)_{j\in I}$ denote the coordinate projection
and write $b_I^\ell\coloneqq P_I\circ b^\ell$. Set
\begin{equation}\label{eq:completion-support-pieces}
V_{\ell,I}\coloneqq \{u\in V_\ell:
\mu_j^\ell(u)>0\text{ for }j\in I,\ 
\mu_j^\ell(u)=0\text{ for }j\in J\setminus I\},
\qquad
Y_{\ell,I}\coloneqq b_I^\ell(V_{\ell,I}).
\end{equation}

Applying Lemma~\ref{lem:subanalytic-right-inverse} to
$b_I^\ell|_{V_{\ell,I}}:V_{\ell,I}\to Y_{\ell,I}$
gives a globally subanalytic right inverse $s_{\ell,I}:Y_{\ell,I}\to V_{\ell,I}$.
The following diagrams commute.
\begin{equation*}
\begin{tikzpicture}[baseline=(current bounding box.center),>=stealth,x=0.8cm]
\node (V) at (0,0) {$V_\ell$};
\node (M) at (3,0) {$N_0$};
\node (G) at (3,-3.2) {$\overline\Gamma$};
\draw[right hook->] (V) -- node[above] {$\chi_\ell$} (M);
\draw[->>] (M) -- node[right] {$\pi|_{N_0}$} (G);
\draw[->] (V) -- node[below left] {$(b^\ell,\mu^\ell)$} (G);
\node (Ysource) at (6,0) {$Y_{\ell,I}$};
\node (VI) at (9,0) {$V_{\ell,I}$};
\node (Vright) at (12,0) {$V_\ell$};
\node[anchor=base west,inner sep=0pt] at (Vright.base east)
  {$\displaystyle {}=\bigsqcup_{\varnothing\ne I'\subset J}V_{\ell,I'}$};
\node (Y) at (9,-3.2) {$Y_{\ell,I}$};
\node (B) at (12,-1.6) {$\overline M$};
\node (BI) at (12,-3.2) {$P_I(\overline M)$};
\draw[->,dashed] (Ysource) -- node[above] {$\exists\,s_{\ell,I}$} (VI);
\draw[->] (Ysource) -- node[below left] {$\operatorname{id}_{Y_{\ell,I}}$} (Y);
\draw[right hook->] (VI) -- (Vright);
\draw[->>] (VI) -- node[right] {$b_I^\ell|_{V_{\ell,I}}$} (Y);
\draw[->] (Vright) -- node[right] {$b^\ell$} (B);
\draw[->>] (B) -- node[right] {$P_I$} (BI);
\draw[right hook->] (Y) -- (BI);
\end{tikzpicture}
\end{equation*}

Applying Corollary~\ref{thm:analytic-partition}(2) to $s_{\ell,I}$, we obtain a finite partition
\begin{equation}\label{eq:completion-analytic-sections}
Y_{\ell,I}=\bigsqcup_{k=1}^{N_{\ell,I}} M_{\ell,I,k},
\qquad
s_{\ell,I,k}\coloneqq s_{\ell,I}|_{M_{\ell,I,k}},
\end{equation}
such that each restriction $s_{\ell,I,k}:M_{\ell,I,k}\to V_{\ell,I}$
is real-analytic and globally subanalytic.
Here $b_I^\ell(s_{\ell,I,k}(a))=a$ for every $a\in M_{\ell,I,k}$.
Each $M_{\ell,I,k}$ is a locally closed, globally subanalytic embedded
real-analytic manifold.

Index the pieces $M_{\ell,I,k}$ in \eqref{eq:completion-analytic-sections}
by a single index $i$, writing $M_i\coloneqq M_{\ell,I,k}$ and $J_i\coloneqq I$.
For $a\in M_i$, let $Z_a$ be as in
\eqref{eq:completion-fiber-definition}, with $J$ replaced by $J_i$.
Write $s_i\coloneqq s_{\ell,I,k}$, and define
\begin{equation}\label{eq:completion-new-weights}
\beta_i\coloneqq b^\ell\circ s_i,\qquad
\theta_i\coloneqq \mu^\ell\circ s_i,\qquad
\lambda_i\coloneqq P_I\circ\theta_i.
\end{equation}
Let
$\iota_i:M_i\hookrightarrow\prod_{j\in I}\partial\Omega_j$ be the inclusion.
By \eqref{eq:completion-coordinate-maps},
\eqref{eq:completion-analytic-sections}, and
\eqref{eq:completion-new-weights}, we have
\begin{equation}\label{eq:completion-lift-identities}
\pi\circ\chi_\ell\circ s_i=(\beta_i,\theta_i),
\qquad P_I\circ\beta_i=\iota_i.
\end{equation}

For every $a\in M_i$, \eqref{eq:completion-support-pieces}--\eqref{eq:completion-new-weights}
give $(\beta_i(a),\theta_i(a))\in\overline\Gamma$ and
$\sum_{j\in I}\lambda_{i,j}(a)=1$.
Differentiating $P_I\circ\beta_i=\iota_i$ in \eqref{eq:completion-lift-identities} gives
\begin{equation}\label{eq:completion-coordinate-derivative}
d \beta_{i,j}(a)[v]=v_j,\qquad j\in I,\quad v\in T_aM_i.
\end{equation}
By \eqref{eq:completion-support-pieces},
\begin{equation}\label{eq:completion-new-support}
\theta_{i,j}(a)=0\text{ for }j\in J\setminus I,\qquad
\lambda_{i,j}(a)>0\text{ for }j\in I.
\end{equation}
The functions $\lambda_{i,j}$, $j\in I$, are real-analytic and globally subanalytic.

Substitute $u=(\chi_\ell\circ s_i)(a)$ and
$\zeta=d (\chi_\ell\circ s_i)(a)[v]$ into
the identity $\pi^*\alpha=0$ on $N_0$.
Using \eqref{eq:completion-lift-identities},
\eqref{eq:completion-coordinate-derivative}, and \eqref{eq:completion-new-support}, we obtain
\begin{equation}\label{eq:completion-horizontal-identity}
\begin{aligned}
0
&=\alpha\bigl((\beta_i(a),\theta_i(a)),
  (d \beta_i(a)[v],d \theta_i(a)[v])\bigr)\\
&=\sum_{j\in I}\lambda_{i,j}(a)
  \partial\rho_j(a_j)[v_j]
\end{aligned}
\end{equation}
for every $a\in M_i$ and $v\in T_aM_i$.
Thus $(M_i,\lambda_i)$ satisfies \eqref{eq:parameter-conditions}.

The construction is summarized by the following commutative diagram.
\begin{equation*}
\begin{tikzpicture}[baseline=(current bounding box.center),>=stealth,x=0.9cm]
\tikzset{diagram vertex/.style={minimum width=1.2cm,minimum height=0.9cm,inner sep=1pt}}
\node[diagram vertex] (A) at (0,0) {$M_i\;(=M_{\ell,I,k})$};
\node[diagram vertex] (Ybase) at (2.5,0) {$Y_{\ell,I}$};
\node[diagram vertex] (B) at (5,0) {$V_{\ell,I}$};
\node[diagram vertex] (Vfull) at (7.5,0) {$V_\ell$};
\node[diagram vertex] (C) at (10,0) {$N_0$};
\node[diagram vertex] (D) at (10,-2) {$\overline\Gamma$};
\node[diagram vertex] (Q) at (10,-4) {$P_I(\overline M)$};
\node[diagram vertex] (E) at (10,-6) {$\displaystyle\prod_{j\in I}\partial\Omega_j$};
\draw[right hook->] (A) -- (Ybase);
\draw[->] (Ybase) -- node[above] {$s_{\ell,I}$} (B);
\draw[->] (A) to[bend left=28] node[above] {$s_i\;(=s_{\ell,I,k})$} (B);
\draw[right hook->] (B) -- (Vfull);
\draw[right hook->] (Vfull) -- node[above] {$\chi_\ell$} (C);
\draw[->>] (C) -- node[right] {$\pi|_{N_0}$} (D);
\draw[->] (Vfull) -- node[below left,pos=0.1,inner sep=0pt,xshift=6.5pt,yshift=-6pt] {$(b^\ell,\mu^\ell)$} (D);
\draw[right hook->] (A) -- node[below left] {$(\beta_i,\theta_i)$} (D);
\draw[->>] (D) -- node[right] {$(b,\mu)\mapsto P_I(b)$} (Q);
\draw[right hook->] (Q) -- (E);
\draw[right hook->] (A) -- node[below left] {$\iota_i$} (E);
\end{tikzpicture}
\end{equation*}

We now prove \eqref{eq:compact-fiber-cover}.
By $\pi(N_0)=\overline\Gamma$ and the construction of the pieces $M_i$,
every $(b,\mu)\in\overline\Gamma$ has $a=b_I\in M_i$ for some $i$,
where $I\coloneqq\{j:\mu_j>0\}$, so \eqref{eq:completion-support-fiber} gives $Z_{b,\mu}=Z_a$.
Conversely, \eqref{eq:completion-lift-identities} and \eqref{eq:completion-new-support}
give $Z_a=Z_{\beta_i(a),\theta_i(a)}\subset E_\Gamma$ for every $a\in M_i$.
Thus $E_\Gamma=\bigcup_i\bigcup_{a\in M_i}Z_a$.

Fix $i$, and let $I$ be the index set in $M_i=M_{\ell,I,k}$.
Set $\Gamma_i\coloneqq\{(a,\lambda_i(a)):a\in M_i\}$.
Take $(\widehat b,\widehat\mu)\in\overline{\Gamma_i}$, and choose a sequence
$a_k\in M_i$ such that $(a_k,\lambda_i(a_k))\to(\widehat b,\widehat\mu)$.
The sequence
$(\beta_i(a_k),\theta_i(a_k))$ lies in the compact set $\overline\Gamma$,
so, after passing to a subsequence, it converges to some
$(b,\mu)\in\overline\Gamma$.
Passing to the limit in \eqref{eq:completion-lift-identities} and
\eqref{eq:completion-new-support} and using $\lambda_i=P_I\circ\theta_i$, we obtain
\begin{equation}\label{eq:completion-limit-coordinates}
b_I=\widehat b,\qquad
\mu_I=\widehat\mu,\qquad
\mu_j=0\text{ for }j\in J\setminus I.
\end{equation}
By \eqref{eq:completion-limit-coordinates},
\[
\sum_{j\in J}\mu_j|z_j-b_j|^2
=\sum_{j\in I}\widehat\mu_j|z_j-\widehat b_j|^2
\]
for all $z\in\overline\Omega$.
Thus \eqref{eq:completed-fiber-definitions} gives $Z_{\widehat b,\widehat\mu}=Z_{b,\mu}$,
and since $(b,\mu)\in\overline\Gamma$, we obtain
$E_{\Gamma_i}\subset E_\Gamma$.
Thus \eqref{eq:compact-fiber-cover} holds.

Now let $(N_k,\nu_k)$, $1\le k\le s$, be the pairs given by
Lemma~\ref{lem:contact}. By \eqref{eq:contact-fiber-cover} and
\eqref{eq:original-fibers-in-completion}, we have
\[
Z(f)\cap\overline\Omega
\subset \bigcup_{k=1}^s\ \bigcup_{a\in N_k} Z_a
\subset \bigcup_{k=1}^s E_{\Gamma_{N_k,\nu_k}}
\eqqcolon E.
\]
Each $E_{\Gamma_{N_k,\nu_k}}$ is a compact globally subanalytic subset of
$\partial\Omega$, and so is $E$.
For each $(N_k,\nu_k)$, we choose a finite family of new pairs as in
\eqref{eq:compact-fiber-cover}. We list them all as $(M_i,\lambda_i)$.
Thus \eqref{eq:barrier-fiber-cover} holds.
\end{proof}

\section*{AI Declaration}
The authors used artificial-intelligence tools for language editing, \LaTeX{}
formatting, and assistance with local mathematical reasoning. The proof strategy and
mathematical development are the authors’ own. We have carefully reviewed
the entire manuscript and take full responsibility for its content,
including all mathematical claims and references, and the final manuscript.

\par

% Manually formatted bibliography, embedded directly.
\providecommand{\bysame}{\leavevmode\hbox to3em{\hrulefill}\thinspace}
\providecommand{\MR}{\relax\ifhmode\unskip\space\fi MR }
\providecommand{\MRhref}[2]{%
  \href{http://www.ams.org/mathscinet-getitem?mr=#1}{#2}
}
\providecommand{\href}[2]{#2}

\end{document}